\documentclass[11pt,a4paper]{article}
\usepackage[T1]{fontenc}
\usepackage{lmodern}
\usepackage[english]{babel}
\usepackage[margin=25mm,top=24mm,bottom=26mm,footskip=13mm]{geometry}
\usepackage{amsmath,amssymb,amsthm}
\usepackage{graphicx,booktabs,tabularx}
\usepackage{microtype}
\usepackage{enumitem}
\usepackage{algorithm,algorithmic}
\usepackage{caption}
\usepackage{placeins}
\usepackage{mathtools}
\newcommand{\A}{\mathcal{A}}
\newcommand{\ii}{\mathrm{i}}
\newcommand{\dd}{\,\mathrm{d}}
\newcommand{\harm}{\mathcal H}
\newcommand{\curv}{\mathcal K_2}
\newcommand{\coefbox}{\mathcal B_{\mathrm{coef}}}

\usepackage{xcolor}
\definecolor{linkblue}{RGB}{24,64,105}
\definecolor{peakgreen}{RGB}{0,103,96}
\definecolor{peakrust}{RGB}{158,64,31}
\usepackage{tikz}
\usetikzlibrary{arrows.meta}
\newcommand{\decisionnote}[2]{\par\smallskip\noindent
  \begingroup\setlength{\fboxsep}{7pt}%
  \colorbox{linkblue!6}{\parbox{\dimexpr\linewidth-2\fboxsep\relax}{%
  \small\textcolor{linkblue}{\textbf{#1}}\enspace #2}}\endgroup\par\smallskip}
\usepackage[colorlinks=true,allcolors=linkblue,linktoc=all,
  pdftitle={Sequential Min-Max Design for Peak Power in Vibrating Trusses and Frames},
  pdfauthor={Saman Khorramian},pdfdisplaydoctitle=true]{hyperref}
\usepackage{bookmark}
\setlist{itemsep=2pt,topsep=5pt}
\allowdisplaybreaks[2]
\newtheorem{theorem}{Theorem}[section]
\newtheorem{lemma}[theorem]{Lemma}
\theoremstyle{remark}
\newtheorem{remark}[theorem]{Remark}
\newcommand{\R}{\mathbb{R}}

\title{Sequential Min--Max Design for Peak Power\\in Vibrating Trusses and Frames}
\author{Saman Khorramian\\\small Czech Technical University in Prague, Artificial Intelligence Center\\\normalsize\thanks{Email: \href{mailto:saman.khoramian@gmail.com}{\texttt{saman.khoramian@gmail.com}}}}
\date{}
\begin{document}
\maketitle

\begin{abstract}
Sizing a reversible drive requires the largest instantaneous power
it must supply or absorb. Two equal-mass trusses under the
same pulse require almost identical positive work per cycle, yet their
peak powers differ by \(70.4\%\). We study this rating as a sequential
min--max problem: choose feasible member areas, then maximize absolute
input power over a complete period. For the undamped forced response we
derive a localization bound for competing peaks and exhibit a
subresonant structure for which a local minimax pair selects an
improvable design. We separate temporal approximation from design
error and use peak enclosures to accept changes or discard catalogue
entries. The method accommodates nonlinear frame stiffness without
requiring a design-level semidefinite program. For a two-tone truss
we bound the loss of four computed designs by \(2\,\mu\mathrm W\).
For a rotating load an independent contraction argument proves that
zero power is attainable. A constrained search gives a feasible
positive peak below \(4.244\times10^{-15}\) in normalized units, yet
the first modal displacement amplitude increases more than elevenfold.
A low port rating alone therefore need not imply weak vibration.
\end{abstract}


\section{Introduction}\label{sec:introduction}

A bidirectional actuator can both supply and absorb energy. When
one rating covers both directions, the largest magnitude of
instantaneous power sizes the drive. In our four-bay truss, two
equal-mass designs each require about \(48.87\)~J of positive work
per cycle, yet one needs \(1.42\)~kW and the other \(2.41\)~kW.
Both meet the same response limits; both have zero net work.

Summing power at a shared port allows cancellation. Separate motors
may need individual ratings, a one-way source a positive input limit,
and a clearance constraint a bound on motion. Even zero port power
can coexist with vibration.

\paragraph{Which dynamic objective?}
The term \emph{dynamic compliance} covers different measurements.
Niu et al.~\cite{niu2018} compare several objectives. Jog~\cite{jog2002}
uses cycle-averaged input power with dissipation. For a single real
harmonic, Olhoff and Du~\cite{olhoff2016} use the magnitude of
the force--displacement amplitude pairing. This has units of energy
and can hide motion near an antiresonance~\cite{silva2019}. In our
undamped model it ranks designs like peak power at one common-phase
frequency (Section~\ref{sec:separation}), but not generally for several
harmonics. Related robust equivalences require specified load sets and
subresonant operation~\cite{tyburec2026}.

\paragraph{From a port rating to a design problem.}
One structure must serve the entire cycle. Changing its areas can
reduce power at the old critical instant while raising a different
crest (page~\pageref{sec:graphic}). The designer therefore chooses
areas first, then searches all phases. The comparison below separates
this inner search from the optimization of the structure.

\begin{center}\small
\renewcommand{\arraystretch}{1.13}\setlength{\tabcolsep}{4pt}
\begin{tabularx}{\linewidth}{@{}>{\raggedright\arraybackslash}p{.23\linewidth}>{\raggedright\arraybackslash}p{.32\linewidth}>{\raggedright\arraybackslash}X@{}}
\toprule
Approach & Treatment of phase & Implication for design\\
\midrule
Heidari et al.~\cite{heidari2009} & Analytic peak for one frequency.
& A convex design formulation needs additional structure (Section~\ref{sec:separation}).\\
Ma et al.~\cite{ma2025} & Exact trigonometric inequalities for several harmonics.
& Their penalized relaxation addresses the design equations separately.\\
Jin et al.~\cite{jin2020} & General local minimax and maximization oracle concepts.
& The scope of a local response must be checked for the physical payoff.\\
This study & Bound the largest magnitude over a full period.
& Compare feasible trials directly; bound design loss when a global lower bound is available.\\
\bottomrule
\end{tabularx}
\end{center}

\noindent\textbf{Three contributions.}
\emph{Theory:} we bound how far competing crests can move and give
a subresonant example where a local saddle suggests an improvable design.
\emph{Method:} we separate errors in time and design, then use peak
intervals to accept trials and eliminate catalogue entries.
\emph{Practice:} we change the objective on a fixed catalogue and
the search rule on a fixed mechanical problem, distinguishing
observed reductions from proven limits.

\subsection{Design decision and guarantee}\label{sec:overview}
Unless stated otherwise, we use the following assumptions.
\begin{enumerate}[label=\textbf{A\arabic*.},ref=A\arabic*,leftmargin=2.4em]
 \item\label{ass:load} The load is a prescribed finite harmonic sum.
 We use the undamped forced periodic response, without free motion.
 \item\label{ass:model} The supported mass and stiffness matrices are
 symmetric and polynomial in the areas. Static equilibrium and each
 retained harmonic solve are uniquely determined.
 \item\label{ass:set} The nonempty design set is closed, with positive
 mass weights, a finite budget and fixed positive matrix margins as
 in~\eqref{eq:feasible}. Response restrictions use the original load.
\end{enumerate}

\begin{theorem}[Full-period design guarantee]\label{thm:overview}
Under \ref{ass:load}--\ref{ass:set}, write \(g=f^\top\dot x\) for
signed power. Let \(C_T\) be the maximum of \(|g|\) on a fixed phase
mesh of maximum spacing \(\Delta\). Let \(L,U\) enclose the full peak
at each design, and \(L_T\le\min_{a\in\A}C_T(a)\). For feasible \(a,b\),
\[
\boxed{\begin{aligned}
 v_* &= \min_{a\in\A} C(a),\qquad C(a)=\max_{0\le\theta\le2\pi}|g(\theta,a)|,\\
 U(b)<L(a)&\ \Longrightarrow\ C(a)-C(b)\ge L(a)-U(b)>0,\\
 0&\le C(b)-v_*\le C_T(b)-L_T+
 \tfrac{\Delta^2}{8}\|\partial_\theta^2g(\cdot,b)\|_\infty .
\end{aligned}}
\]
\end{theorem}
\begin{proof}
The forced coefficients are continuous on the compact design set,
so both extrema exist. The second line compares the two enclosures.
Linear interpolation of signed power bounds its deviation from the
interpolant by the last term (Theorem~\ref{thm:loss}). The interpolant's
magnitude never exceeds \(C_T(b)\), and \(L_T\le v_*\).
\end{proof}

\decisionnote{How to read the bound.}{A trial improves the rating
if its upper endpoint falls below the current lower endpoint. To bound
how much further the rating could fall, one needs a lower bound valid
for every design. A locally optimized sample value cannot supply it.}

\clearpage
\phantomsection\label{sec:graphic}
\pdfbookmark[1]{Graphical summary and reading guide}{graphic-summary}
\begingroup
\setlength{\parindent}{0pt}
{\sffamily\bfseries\small\color{peakgreen}GRAPHICAL SUMMARY \hfill PEAK POWER IN VIBRATING STRUCTURES}\par
\vspace{4pt}{\color{peakgreen}\hrule height 1.2pt}
\vspace{12pt}
{\sffamily\bfseries\fontsize{21}{24}\selectfont\color{linkblue}Nearly equal work, different peak ratings\par}
\medskip
Two trusses have the same mass, loading and response limits.
Their positive work per cycle differs by less than \(0.00131\)~J,
yet the drive for B must handle a \textbf{70.4\% higher peak}.
The two designs were selected to illustrate this possibility
(Section~\ref{sec:metrics}).\par
\medskip
\resizebox{\linewidth}{!}{%
\begin{tikzpicture}[x=1cm,y=1cm,font=\sffamily\small]
\node[anchor=west,font=\sffamily\bfseries\small] at (0,1.85) {Design};
\node[anchor=west,font=\sffamily\bfseries\small] at (2,1.85) {Positive work};
\node[anchor=west,font=\sffamily\bfseries\small] at (5.4,1.85) {Peak magnitude};
\foreach \row/\entry/\work/\peak/\bar/\shade in
 {1.15/A/48.86731/1.417/4.6755/peakgreen,0.34/B/48.86603/2.415/7.969/peakrust}{
 \node[anchor=west,font=\sffamily\bfseries] at (0,\row) {\entry};
 \node[anchor=west] at (2,\row) {\work\ J};
 \fill[\shade] (5.5,\row-.22) rectangle ++(\bar,.44);
 \node[anchor=west,text=\shade,font=\sffamily\bfseries] at (5.6+\bar,\row) {\peak\ kW};
}
\draw[black!50] (5.5,0.02) -- (5.5,1.49);
\end{tikzpicture}}\par
\vfill
{\sffamily\bfseries\large\color{linkblue}Which decision comes first?}\par
\medskip
\resizebox{\linewidth}{!}{%
\begin{tikzpicture}[x=1cm,y=1cm,font=\sffamily\small,
 stage/.style={align=center,minimum width=4.45cm,minimum height=1.28cm,fill=linkblue!6,text=linkblue},
 flow/.style={-{Stealth[length=2mm]},line width=.85pt,peakgreen}]
 \node[stage] (area) at (0,0) {\textbf{Choose areas}\\Check feasibility};
 \node[stage] (phase) at (5.4,0) {\textbf{Search the full cycle}\\Keep the largest \(\lvert g\rvert\)};
 \node[stage] (compare) at (10.8,0) {\textbf{Compare designs}\\Use peak intervals};
 \draw[flow] (area.east) -- (phase.west);
 \draw[flow] (phase.east) -- (compare.west);
\end{tikzpicture}}\par
\medskip
\textbf{Sequential design.} Each area vector faces its own worst phase.
Even a small trial step can change which crest sets the rating.\par
\smallskip
\textbf{Simultaneous saddle test.} Each side moves alone:
the design is tested at a fixed phase, and the phase at a fixed design.
A local test of that pair can miss a higher crest elsewhere.\par
\vfill
{\sffamily\bfseries\large\color{linkblue}One phase improves while another gets worse}\par
\smallskip
In the dimensionless example of Section~\ref{sec:optimality}, change
the area parameter from \(s=0\) to \(s=1/2\). The two marked phases
were tied before the change.\par
\smallskip
\resizebox{\linewidth}{!}{%
\begin{tikzpicture}[x=.136cm,y=2.15cm,font=\sffamily\small]
 \draw[black!35] (0,0) -- (90,0);
 \draw[black!25,densely dotted] (0,1) -- (90,1);
 \draw[black!55] (0,0) -- (0,1.09);
 \foreach \phase/\tick in {0/0,22.5/\pi/8,45/\pi/4,67.5/3\pi/8,90/\pi/2}
   {\draw[black!50] (\phase,0) -- ++(0,-.04);
    \node[below] at (\phase,-.05) {\(\tick\)};}
 \node[left] at (0,0) {0};
 \node[left] at (0,1) {1};
 \node[rotate=90] at (-7,.52) {\(\lvert g\rvert\)};
 \node[right] at (92,0) {phase \(\theta\)};
 \draw[linkblue,dashed,line width=.9pt] plot[domain=0:90,samples=181] (\x,{abs(cos(4*\x))});
 \draw[peakrust,line width=1.2pt] plot[domain=0:90,samples=241] (\x,{abs(cos(4*\x)+4/63*cos(2*\x-45))});
 \fill[peakrust] (0,1.0449) circle[radius=1.9pt];
 \fill[peakrust] (45,.9551) circle[radius=1.9pt];
 \node[above right,text=peakrust] at (0,1.055) {\textbf{1.045}};
 \node[above,text=peakrust] at (45,1.025) {\textbf{0.955}};
 \draw[linkblue,dashed,line width=1pt] (59,1.28) -- (65,1.28);
 \node[right] at (65,1.28) {\(s=0\)};
 \draw[peakrust,line width=1.2pt] (78,1.28) -- (84,1.28);
 \node[right] at (84,1.28) {\(s=1/2\)};
\end{tikzpicture}}\par
{\small At \(\pi/4\) the magnitude falls below one, but at \(0\) it
already exceeds one. These are values at fixed phases. The second
gives a lower bound on the new peak over the full cycle.\par}
\vfill
{\color{peakgreen}\hrule height .7pt}\smallskip
{\sffamily\bfseries\color{peakgreen}Reading guide}\par\smallskip
{\small
\begin{tabularx}{\linewidth}{@{}lX@{}}
Practitioners & Start with the examples in Section~\ref{sec:numerical} and the checklist in Appendix~\ref{sec:checklist}.\\
Structural optimizers & See Sections~\ref{sec:minmax}, \ref{sec:iterative} and \ref{sec:portal}--\ref{sec:scalar} for constraints and trial decisions.\\
Applied mathematicians & See Sections~\ref{sec:separation}--\ref{sec:pw} and Appendices~\ref{sec:lift}--\ref{sec:poly} for the proofs and peak tests.
\end{tabularx}\par}
\endgroup
\clearpage

\section{Mechanical model and response elimination}\label{sec:minmax}
\begin{center}\small
\begin{tabularx}{\linewidth}{@{}lX@{}}
\toprule
Notation & Meaning \\
\midrule
\(a_i,K_i,M_i\) & Member area and its stiffness and mass contributions in an affine truss \\
\(P,\theta,\harm,N\) & Physical period, phase, active harmonic indices and largest forcing order \\
\(D_k,c_j,d\) & Dynamic matrix, power coefficient and power degree bound \\
\(T,\Delta,h\) & Number of distinct phase samples, maximum phase spacing and design step radius \\
\(L,U,L_T\) & Peak endpoints at one design; lower bound on the sampled design optimum \\
 \(\curv,E_T\) & Bound on phase curvature and resulting sampling allowance \\
\(Q_\tau,H_{\sigma\tau},J_{\sigma\tau}\) & Fourier and real interval Gram matrices (Appendix~\ref{sec:poly}) \\
\bottomrule
\end{tabularx}
\end{center}
\subsection{Time, frequency and admissible areas}
Let \(a\) collect the variable cross-sectional areas after the support
constraints have been imposed. The free displacement \(x(t)\in\R^n\)
satisfies
\begin{equation}\label{eq:motion}
 M(a)\ddot x(t)+K(a)x(t)=f(\theta),\qquad
 \theta=\omega_0t,\qquad P=2\pi/\omega_0.
\end{equation}
Dots denote derivatives with respect to physical time \(t\) in seconds.
Phase is in radians, and harmonic \(k\) has frequency \(k/P\) in Hz.
The period \(P\) is a physical duration. The grid size \(T\) counts
distinct phases; its largest gap \(\Delta\) includes the wrap back to
the first phase. Changing \(T\) does not change the loading frequency.
The force has the finite expansion
\begin{equation}\label{eq:load}
 f(\theta)=F_0+\sum_{k\in\harm}
 (F_k\cos k\theta+G_k\sin k\theta),\qquad
 \harm\subseteq\{1,\ldots,N\}.
\end{equation}
The prescribed vectors are independent of the design. We take only
the forced periodic solution; no homogeneous motion is added. For a
nonempty set of harmonics we take \(N=\max\harm\).

Set \(D_k(a)=K(a)-(k\omega_0)^2M(a)\), including \(D_0=K\).
This dynamic stiffness balances elastic restoring force against
inertia at order \(k\). A small singular value indicates a direction
in which forcing can produce a large displacement.
For the supported models considered here, \(M,K\) are symmetric
with polynomial entries, allowing fixed masses and members. Write
\(q^\top a+m_{\rm fix}\) for structural mass, where \(q_i>0\)
includes all members sharing area \(a_i\). For prescribed positive
margins \(\mu,\kappa,\eta_k\) use the nonempty set
\begin{equation}\label{eq:feasible}
 \A=\left\{a\in\mathcal D:
 \begin{array}{l}
 a\ge0,\quad q^\top a+m_{\rm fix}\le m_\circ,\quad
 M(a)\succeq\mu I,\quad K(a)\succeq\kappa I,\\
 \sigma_{\min}(D_k(a))\ge\eta_k\ (k\in\harm),\quad
 h_\ell(a)\le0\ (\ell=1,\ldots,m)
 \end{array}\right\}.
\end{equation}
The floors \(\mu,\kappa\) protect the mass and static stiffness
matrices; \(\eta_k\) limits amplification in the harmonic solve.
Here \(\mathcal D\) is closed and specifies any area ranges, equalities
or catalogue. The optional continuous functions \(h_\ell\) enforce
response limits under the full load. In the examples, positive lower
bounds on mass and stiffness follow from the area minima, fixed nodal
masses where present, and the stated stiffness checks. A finite
catalogue is screened before any comparison of objectives.

Positive mass weights give boundedness, and the closed restrictions
give compactness. The singular-value floor bounds
\(\|D_k^{-1}\|_2\le1/\eta_k\); excluding only zero determinants
would allow an unbounded inverse. This floor can admit indefinite
matrices and need not define a convex set. In contrast, operation
below the first natural frequency requires \(D_{\max\harm}\succ0\).
We check it in the pulse experiments by computing the lowest
eigenvalue of \(M^{-1/2}KM^{-1/2}\), taking the square root and
dividing by \(2\pi\) to obtain Hz.

\subsection{Forced harmonic response}
For a fixed design, solve
\[
 KX_0=F_0,\qquad D_kX_k=F_k,\qquad D_kY_k=G_k\quad(k\in\harm).
\]
Indeed, inserting \(x=X_0+\sum_{k\in\harm}(X_k\cos k\theta+
Y_k\sin k\theta)\) in~\eqref{eq:motion} and matching each harmonic
gives precisely these systems. Nonsingularity determines the forced
coefficients uniquely, even if an unforced mode could support free
motion. Differentiating with respect to \(t\) yields
\begin{equation}\label{eq:velocity}
 \dot x(t)=\omega_0\sum_{k\in\harm} k
 (Y_k\cos k\theta-X_k\sin k\theta).
\end{equation}
Although \(X_0\) adds no velocity, \(F_0^\top\dot x\) contributes
to instantaneous power. With force in newtons and velocity in
metres per second, the signed power \(g\) and its absolute peak
\(C\) are in watts:
\begin{equation}\label{eq:peak}
 g(\theta,a)=f(\theta)^\top\dot x(t),\qquad
 C(a)=\max_{0\le\theta\le2\pi}|g(\theta,a)|,\qquad
 v_*=\min_{a\in\A} C(a).
\end{equation}
A negative value describes energy returned to the forcing system.
The maximum positive input \(\max_\theta\max(g,0)\) can be smaller
than \(C\). Since
\[
 g(\omega_0t,a)=\frac{\mathrm d}{\mathrm dt}
 \left(\tfrac12\dot x^\top M\dot x+\tfrac12 x^\top Kx\right),
\]
the signed mean over a period vanishes. For a comparison based on
energy supplied, we use positive work
\(W_+=\int_0^P\max\{g(\omega_0t,a),0\}\dd t\) or its mean power
\(W_+/P\). The positive part is taken after summing over coordinates.

\paragraph{What an average can control.}
Let \(\langle u\rangle=P^{-1}\int_0^P u\dd t\) and \(g_\pm=\max(\pm g,0)\).
Periodicity gives \(\langle g_+\rangle=\langle g_-\rangle
=W_+/P=\langle|g|\rangle/2\). Thus
\[
 \max g=\max g_+,\qquad C=\max\{\max g_+,\max g_-\},\qquad
 2W_+/P\le\sqrt{\langle g^2\rangle}\le C .
\]
The last two inequalities are Cauchy--Schwarz and the pointwise bound.
The two directional peaks need not agree. At \(\omega_0=1\), take \(M=I,\ K=\operatorname{diag}(2,2,5,5)\)
and force components \(1+\sin\theta,\cos\theta,
(1+\sin2\theta)/2,\cos(2\theta)/2\).
Each active scalar dynamic stiffness is one. In each pair the
oscillatory self-products cancel, leaving
\(g=\cos\theta+\tfrac12\cos2\theta\).
Writing \(u=\cos\theta\) gives \(u^2+u-1/2\), with range
\([-3/4,3/2]\); reversing time in the load interchanges the two
directional peaks.

Bandwidth does give a converse estimate. For the zero-mean power
series~\eqref{eq:series}, each nonconstant coefficient satisfies
\(|c_j|\le\langle|g|\rangle\) by its Fourier integral. Hence
\[
 C\le 2\sum_{j=1}^d |c_j|
 \le \min\{4d W_+/P,\sqrt{2d}\,\langle g^2\rangle^{1/2}\},
\]
where the second estimate uses Cauchy--Schwarz and orthogonality.
The constants depend on the available harmonics. Neither estimate
implies that an ordering by work is preserved by the maximum.

\begin{remark}[Viscous damping]
Adding \(C_{\rm d}(a)\dot x\) to the left of~\eqref{eq:motion}, with
\(C_{\rm d}\) real symmetric and positive semidefinite, replaces the
positive-frequency matrix by \(D_k+\ii k\omega_0 C_{\rm d}\), complex
symmetric rather than Hermitian. For proportional damping, modes with
positive damping have no pole on the real frequency axis; undamped
modes still require a resonance check. The mean signed power becomes
\(P^{-1}\int_0^P\dot x^\top C_{\rm d}\dot x\dd t\), generally positive.
The full-period comparison still applies to a unique periodic response,
but neither the zero-mean reduction nor the rotating-load certificate
carries over in general.
\end{remark}

\subsection{Rational coefficients and the phase variable}
Let \(\widehat f_k=(F_k-\ii G_k)/2\) for \(k\in\harm\),
\(\widehat f_0=F_0\), with conjugate symmetry and zeros at absent
frequencies. Set \(\widehat v_k=\ii k\omega_0 D_{|k|}^{-1}\widehat f_k\)
at active nonzero frequencies and zero elsewhere. Multiplication gives
\begin{equation}\label{eq:series}
 g(\theta,a)=\sum_{j=-d}^d c_j(a)e^{\ii j\theta},\quad
 c_j=\sum_{k=-N}^N\widehat f_{j-k}^{\,\top}\widehat v_k,\quad
 d\le 2N,\qquad c_{-j}=\overline{c_j}.
\end{equation}
In this series \(k\) indexes a response harmonic, whereas \(c_j\)
measures the complex amplitude of \emph{power} at order \(j\).
Force and velocity mix through sums and differences of their orders,
so the highest power order \(d\) can be twice the forcing order \(N\).
The transpose is bilinear here; the negative frequencies already
supply the conjugates. In particular \(c_0=0\). Each response solve
has rational entries in \(a\) by the adjugate formula. Thus \(c_j\)
is continuous on \(\A\), as is \(C\), so the minimum exists.

\begin{theorem}[Equivalent design problems]\label{thm:minmax}
Under \ref{ass:load}--\ref{ass:set}, for each retained \(k\) write \(P_k=\det D_k\), and let
\(Q_{jik}\) be entry \((j,i)\) of \(\operatorname{adj} D_k\).
Define the real time factors
\[
 R_{ijk}(\theta)= k\omega_0 f_j(\theta)
                 (G_{k,i}\cos k\theta-F_{k,i}\sin k\theta).
\]
Let \(\mathcal R_{ijk}(s,c)\) be their polynomial expressions in
\(s=\sin\theta,\ c=\cos\theta\). On~\eqref{eq:feasible},
\begin{equation}\label{eq:minmax}
\begin{aligned}
 v_* &= \min_{a\in\A}\max_{\theta\in[0,2\pi]}
 \left|\sum_{k\in\harm}\sum_{i,j=1}^n
 \frac{Q_{jik}(a)}{P_k(a)}R_{ijk}(\theta)\right|\\
 &= \min_{a\in\A}\max_{s^2+c^2=1}
 \left|\sum_{k\in\harm}\sum_{i,j=1}^n
 \frac{Q_{jik}(a)}{P_k(a)}\mathcal R_{ijk}(s,c)\right|.
\end{aligned}
\end{equation}
Both representations have the same minimizing designs.
\end{theorem}
\begin{proof}
Since \(D_k\) has polynomial entries, the adjugate and determinant
are polynomial and the stated ratios are entries of its inverse.
Expand the velocity solves in~\eqref{eq:velocity}, pair coordinate
\(j\) with \(f_j\), and sum to obtain the first expression pointwise.
Real and imaginary parts of \((c+\ii s)^k\) give the required
polynomials, of degree at most \(2N\) after multiplication by the
force. A period covers the entire circle. This proves equality before
minimizing and hence the claim.
\end{proof}

For this pointwise identity it suffices that static equilibrium exists
and every retained dynamic matrix is nonsingular. The additional
margins in~\eqref{eq:feasible} are used for existence and uniform
bounds. In the response computations, each \(D_k\) can be factored once for
its two right-hand sides; determinants, adjugates and explicit
inverses are unnecessary.

\paragraph{Trusses and frames.}
For a truss, grouping members of common area gives
\(K=K_0+\sum_\ell a_\ell K_\ell\) and
\(M=M_0+\sum_\ell a_\ell M_\ell\). For example, a frame with square
sections of area \(a_\ell\) has second moment \(a_\ell^2/12\).
The axial and bending stiffness contributions then scale as \(a_\ell\)
and \(a_\ell^2\), respectively, in an Euler--Bernoulli model with
fixed geometry. The rational argument still applies for a polynomial
mass model, even when the affine lift of Appendix~\ref{sec:lift} does not.
For models with rotations, generalized force and velocity include
moment and angular velocity in conjugate pairs. Matrix norms and
condition numbers for frames depend on the relative scaling of
translations and rotations; we specify the coordinates in the example.

\subsection{Relation to the harmonic truss problem of Ma et al.}\label{sec:ma}
The order of the decisions is essential. A single area vector must
serve at \emph{every} phase. Here ``sequential'' means that the design
is chosen first and its worst phase is then determined globally. It
does not mean that time is a dynamic adversary, or that a local
maximum in phase suffices.

\begin{theorem}[Elimination of the truss state]\label{thm:ma}
Take \(F_0=0\), \(\harm=\{1,\ldots,N\}\) (allowing zero force coefficients),
\(K=\sum_i a_iK_i\) and \(M=\sum_i a_iM_i\), with symmetric positive
semidefinite element matrices. Use the \emph{same} design set
\(\mathcal B\) in both problems, with \(a\ge0\), \(q^\top a\le m_\circ\),
\(D_N\succeq0\) and all retained \(D_k\) nonsingular. We use only
the prescribed harmonics, without free vibrations. For the zero-mean
forced velocity, the physical problem of Ma et al.~\cite[arXiv v2, Eqs.~(10)--(11)]{ma2025}
restricted to \(\mathcal B\) has exactly the value and minimizing areas
of the following specialization of~\eqref{eq:minmax}:
\begin{equation}\label{eq:ma}
 \inf_{a\in\mathcal B}\ \max_{0\le\theta\le2\pi}
 \left|f(\theta)^\top\!\sum_{1\le |k|\le N}
 \ii k\omega_0 D_{|k|}(a)^{-1}\widehat f_k e^{\ii k\theta}\right| .
\end{equation}
The equality is pointwise in the design. If the common set is compact,
the infimum is attained, provided the set is nonempty.
\end{theorem}
\begin{proof}
In their velocity equation \(M\ddot v+Kv=\dot f\), the coefficient of
\(e^{\ii k\omega_0t}\) gives
\(D_{|k|}\widehat v_k=\ii k\omega_0\widehat f_k\). For each nonzero
index there is just one solution, namely the summand coefficient
in~\eqref{eq:ma}. Negative indices are the conjugates of their positive
partners. Conversely these coefficients with \(\widehat v_0=0\) satisfy
every velocity equation and agree with~\eqref{eq:velocity}. Thus every
admissible area vector has exactly one such state. Substitution in
\(\max_t|f^\top v|\), with \(\theta=\omega_0t\), proves both directions.
Continuity gives the attainment claim.
\end{proof}

Here \(D_N\succ0\) on the common domain, so
\(D_k=D_N+(N^2-k^2)\omega_0^2M\succ0\) for \(1\le k\le N\).
This condition is not required by Theorem~\ref{thm:minmax}.
Adding a positive frequency margin or a stress limit on just one side
would change the comparison. Theorem~\ref{thm:ma} concerns neither
a trace penalty nor a relaxation: the exact temporal epigraph and the
relaxed design problem are separate constructions.

\paragraph{Where relaxation enters.}
In Ma et al.~\cite[Secs.~3--4 and Apps.~B--C]{ma2025}, matching the
Fourier coefficients of both signed epigraph inequalities with
positive semidefinite Gram matrices is exact. At given areas this
is a convex peak test. With areas and velocity both unknown, the
harmonic equations still contain products of areas and states.
Introducing a matrix of response products with its defining
equality is a lift. Replacing the equality by a Schur inequality
permits slack. At zero penalty the relaxed epigraph optimum bounds
the physical minimum from below when every physical point lifts;
the choice of penalty matters. In the notation of
Appendix~\ref{sec:lift}, the Lagrangian term in their preprint Eq.~(45) is
\(\eta\operatorname{tr}(X-G(a))\), which vanishes at every exact
lift. Their tractable Eq.~(47) instead uses
\(\eta\operatorname{tr}X\): it omits a design-dependent term,
so its optimum need not be a lower bound on physical peak power. A feasible set of recovered areas, evaluated by
solving the original equations, instead gives an upper bound.
Appendix~\ref{sec:lift} exhibits the distinction even when the
optimal slack vanishes. The penalty may still move the design.
In their 21-element example~\cite[arXiv v2, Sec.~5.1]{ma2025},
the authors report an unpenalized relaxed value near
\(1.2\times10^{-11}\) but a recovered peak of \(0.0831\);
with penalty weight 10 they report \(0.0216\) for the recovered peak.
These are within-study comparisons. The positive matrix and area
floors in Section~\ref{sec:zero} preclude a direct ranking against
our search.

\paragraph{What changes at a singular boundary?}
For \(k\ne0\), solvability requires \(\widehat f_k\in\operatorname{ran}D_{|k|}\)
(over the complex numbers). All solutions have the form
\[
 \widehat v_k=\ii k\omega_0D_{|k|}^{\dagger}\widehat f_k+n_k,
 \qquad n_k\in\ker D_{|k|},\quad n_{-k}=\overline{n_k}.
\]
One may select the minimum-norm solution by imposing \(n_k=0\).
Alternatively, if every force coefficient lies in the range of
\emph{every} retained block, symmetry makes \(f(\theta)^\top n_k=0\)
for all phases. This includes compatible systems with common ranges
as in the argument of Ma et al.~\cite[Appendix~B]{ma2025}.
Response constraints still require a consistent state selection.

Compatibility at each frequency alone is insufficient. For example,
take \(M=I\), \(K=\operatorname{diag}(4,9)\), \(\omega_0=1\), and
\(f=e_1\cos\theta+e_2\cos2\theta\), with \(e_i\) coordinate vectors.
Both systems are compatible and \(D_2=\operatorname{diag}(0,5)\succeq0\).
Adding \(\alpha e_1\cos2\theta\) to a velocity solution changes power by
\(\alpha\cos\theta\cos2\theta\), whose peak grows unboundedly with
\(|\alpha|\). Thus a non-strict spectral inequality alone does not ensure
state independence. We do not extend the inverse formula or the uniform
bounds below across changes of rank.

\section{What a single frequency permits}\label{sec:separation}
\subsection{Arbitrary phases}
Let \(f=e\cos(\omega t)+b\sin(\omega t)\) have no static component,
\(D=K-\omega^2M\) and \(S=D^{-1}\). Then
\(\dot x=\omega S(b\cos(\omega t)-e\sin(\omega t))\). Symmetry
gives the arbitrary-phase reduction of Heidari et al.~\cite{heidari2009}:
\begin{equation}\label{eq:single}
\begin{aligned}
 \alpha_c&=e^\top S b,\qquad \alpha_s=\tfrac12(b^\top S b-e^\top S e),\\
 g&=\omega\{\alpha_c\cos(2\omega t)+\alpha_s\sin(2\omega t)\},\qquad
 C=\omega\sqrt{\alpha_c^2+\alpha_s^2}.
\end{aligned}
\end{equation}
Indeed the constant terms cancel and the vector of double-angle
functions spans the circle. The two solves with right-hand sides
\(e,b\) suffice even if \(D\) is indefinite. The maximizing phase
can depend on \(a\); elimination of the phase does not require a
product of a fixed time function and a design function.

\subsection{In-phase forces and a convex design SDP}
If \(b=\gamma e\), then
\(C=\omega(1+\gamma^2)|e^\top S e|/2\). A common phase shift
also covers a purely sinusoidal force. On \(D\succeq\eta I\),
\(\eta>0\), the absolute value around the quadratic form is redundant.
An epigraph bound \(C\le z\) is then equivalent to
\begin{equation}\label{eq:schur}
 \begin{bmatrix}
  2z/[\omega(1+\gamma^2)] & e^\top\\ e & D
 \end{bmatrix}\succeq0.
\end{equation}
This is a design SDP for affine \(D\) and semidefinite-representable
side constraints. In contrast, allowing indefinite \(D\) invalidates
this Schur reduction. A vanishing quadratic form there could reflect
cancellation despite nonzero motion.

For a common-phase force \(p\cos(\omega t)\), put \(u=Sp\).
Then \(g=-(\omega/2)p^\top u\sin(2\omega t)\). Integration gives
\[
 C=\tfrac{\omega}{2}|p^\top u|,\quad
 \langle |g|\rangle=2C/\pi,\quad W_+/P=C/\pi,\quad
 \langle\tfrac12\dot x^\top M\dot x\rangle=\tfrac{\omega^2}{4}u^\top Mu .
\]
In fact the first two ratios to \(C\) for magnitude and positive
mean hold for any sine and cosine vectors by~\eqref{eq:single}.
They explain why a one-tone comparison cannot in general isolate
a special effect of the peak as opposed to positive work.

\paragraph{Prescribed versus uncertain direction.}
The robust formulation in~\cite[Sec.~III.B]{heidari2009} allows
\(\|e\|^2+\|b\|^2=1\). With \(w=e+\ii b\),
\(C=\omega|w^\top S w|/2\) by expansion. For \(D\succ0\),
Cauchy--Schwarz bounds the modulus by \(\lambda_{\max}(S)\);
a real unit top eigenvector attains it. Thus the robust epigraph
replaces the off-diagonal blocks of~\eqref{eq:schur} by \(I\) and
the leading block by \(2zI/\omega\). Evaluating that robust design
under a particular rotating force, as in their Section~IV.B,
does not optimize that prescribed rotation. The time identity,
the Schur representation and the implementation (SeDuMi in their
examples) are separate steps.

\paragraph{Solving the convex case without a design SDP.}
On a compact convex set with affine \(D\succeq\eta I\), the real-load
objective \(J=\omega p^\top D^{-1}p/2\) is convex by~\eqref{eq:schur}.
A single solve for \(u\) gives
\(\partial_iJ=-\omega u^\top(\partial_iD)u/2\).
The supporting-plane inequality implies
\[
 J(a)-\min_{\A}J\le\max_{b\in\A}\nabla J(a)^\top(a-b).
\]
Indeed, insert any optimum into the tangent inequality. On a
polytope with an independently guaranteed dynamic floor, this is
a linear optimization bound, valid even for a numerically proposed
design if the solve and bound are validated. If a matrix inequality
defines feasibility, solving that linear subproblem may itself need
an SDP. A local solver alone supplies no comparable certificate.

\subsection{What guarantees a connected design?}\label{sec:continuity}
Disconnected material in a continuum, as discussed in the introduction
of~\cite{ma2025}, is a spatial observation. Weak static support at a
dynamic optimum is discussed in~\cite{olhoff2016}. Neither notion
means discontinuity of a function of areas. On our domain the forced
response and its peak are continuous, including when an optional
member vanishes without loss of rank. A floating subassembly with
rigid displacement \(r\ne0\) would have \(Kr=0\), excluded by the
stiffness floor and also by \(D\succ0\) with \(M\succ0\).
This is a constraint effect. A dynamic singularity instead requires
\(Kr=\omega^2Mr\), and a pole in a particular response additionally
requires modal coupling.

Even the exact convex problem can lose a member. Take two unit masses
grounded by springs of stiffness 2 and 3, joined by a massless spring
of stiffness \(s\in[0,1]\). At \(\omega=1\) let
\(D=\operatorname{diag}(1,2)+s(1,-1)^\top(1,-1)\).
For \(p=(1,2)^\top\), \(D^{-1}p=(1,1)^\top\), so \(J=3/2\)
throughout. Direct solution and the Schur epigraph have the same
minimizers, both with and without the link. The free-node graph
may disconnect even though each mass is supported. Prescribing
positive lower bounds on a connected set of links preserves those
links by construction.

Nor must optimal areas depend continuously on the load. For a point of unit mass at \(\omega=1\), let two alternative supports have
dynamic stiffnesses \(D(s)=\operatorname{diag}(1+s,2-s)\) in two
translation directions, \(s\in\{0,1\}\). For \(p=(1,t)^\top\)
one has \(J(0)-J(1)=(1-t^2)/4\); the unique choice switches at
\(t=1\) with a tie there. With a fixed compact domain, joint
continuity and a unique optimizer at the limiting parameter do imply
continuity there: any subsequential limit of optimizers minimizes
the limit objective by passage to the limit in the defining
inequality, hence all converge to that unique point. These examples
do not identify a cause for any particular published layout.

\subsection{Multiple frequencies}
\begin{lemma}[Product separation]\label{lem:rank}
For a family of real trigonometric powers of common degree bound,
\(|g(\theta,a)|=A(a)B(\theta)\) with nonnegative factors if and only
if the real Fourier coefficient vectors span a space of dimension
at most one.
\end{lemma}
\begin{proof}
Proportional vectors give proportional signed waveforms, hence the
factorization. Conversely choose a nonzero reference \(g_0\) unless
all powers vanish. For each design \(|g|=r|g_0|\) for a constant
\(r\ge0\). Then \((g-rg_0)(g+rg_0)\) vanishes identically. A
nonzero trigonometric polynomial has finitely many zeros on the
circle, so one factor must vanish identically. Fourier uniqueness
gives proportionality.
\end{proof}

Thus variable phase in~\eqref{eq:single} can destroy separation
while preserving the amplitude formula. With multiple harmonics,
a rank-one family still needs only one reference maximum. More
generally, adding the magnitudes of all nonzero sinusoidal terms
is exact only if they attain their individual extrema with a common
sign at one phase, by equality in the triangle inequality.
Even without cross terms, adding harmonic amplitudes can overestimate
the peak: \(|\sin 2\theta|=1\) forces \(\sin4\theta=0\).
When harmonics act on overlapping degrees of freedom, the convolution
in~\eqref{eq:series} also produces sum and difference frequencies.
Thus neither product separation nor independent amplitude maximization
is generally valid. This obstruction still allows exact elimination
of phase by simultaneous nonnegativity tests (Appendix~\ref{sec:poly}).

An alternative to sampling or an SDP is to isolate all roots of
\(\sum_{j=-d}^d j c_j z^{j+d}=0\) on \(|z|=1\) and compare
the magnitudes there. This polynomial is proportional on the circle
to the phase derivative times \(z^d\); a nonconstant waveform has
at most \(2d\) such points and a nonzero absolute maximum is among
them. A constant waveform is immediate. For exact real algebraic
data the two charts in Appendix~\ref{sec:poly} permit real root
isolation after clearing denominators, including endpoints.
Unverified floating-point root filtering can miss clustered roots.

\section{Which local optimum matters for a peak?}\label{sec:optimality}

Write \(\mathbb T=\R/(2\pi\mathbb Z)\) with shortest-arc distance
\(d_{\mathbb T}\), \(H(a,\theta)=|g(\theta,a)|\) and
\(\Theta(a)=\{\theta\in\mathbb T:H(a,\theta)=C(a)\}\).
The designer commits to one structure for the entire cycle.
In the terminology of Jin, Netrapalli and Jordan~\cite[Def.~9]{jin2020},
a \emph{global minimax pair} satisfies
\[
 H(a_*,\theta)\le H(a_*,\theta_*)\le C(a)
 \qquad(\theta\in\mathbb T,\ a\in\A).
\]
Equivalently, \(a_*\) solves~\eqref{eq:peak} and
\(\theta_*\in\Theta(a_*)\). A \emph{local minimum of the peak}
restricts only the competing designs to a relative neighborhood of
\(a_*\). The entire period still enters both peaks. In a finite
catalogue every design is locally minimizing in this topology, so
we compare all feasible alternatives.

In a simultaneous zero-sum game a pure saddle requires the stronger
right inequality \(H(a_*,\theta_*)\le H(a,\theta_*)\): the phase stays
fixed when varying the design. Restricting both unilateral comparisons
to neighborhoods gives a local saddle. Reversing the order gives
\(\max_\theta\min_a H(a,\theta)\le v_*\), since
\(\min_b H(b,\theta)\le H(a,\theta)\le C(a)\). Equality holds exactly
when a global saddle exists: either use its two inequalities, or
pair optimizers of the two orders at the common value. Compactness
and continuity ensure attainment. The reversed order allows the
designer to respond to the revealed phase.

\subsection{Localizing the phase response}
In a constrained, periodic version of~\cite[Def.~14]{jin2020}, a
\emph{local minimax pair} requires a function \(r(\delta)\ge0\)
tending to zero as \(\delta\downarrow0\) such that, for all sufficiently
small \(\delta>0\),
\begin{equation}\label{eq:jin-local}
 H(a_*,\theta)\le H(a_*,\theta_*)\le
 \max_{d_{\mathbb T}(\phi,\theta_*)\le r(\delta)}H(a,\phi)
\end{equation}
whenever \(d_{\mathbb T}(\theta,\theta_*)\le\delta\),
\(a\in\A\) and \(\|a-a_*\|\le\delta\). The phase may readjust, but
only near one crest. If \(\theta_*\) is globally active, this implies
local minimality of \(C\), by bounding the right side by \(C(a)\).
No differentiability is needed. In particular, replacing \(H\) by
\(g^2\) preserves all these order comparisons. It changes the
derivatives at zeros and does not resolve ties between distinct peaks.

\begin{theorem}[Localization near all active phases]\label{thm:localization}
Under \ref{ass:load}--\ref{ass:set}, fix \(a_*\) with \(C(a_*)>0\).
The active set is finite. Let \(m\) be the largest order of vanishing
of \(C(a_*)-H(a_*,\cdot)\) at its zeros. Then \(m\) is even and
\(2\le m\le 2d\). There is a constant \(B>0\) such that for all
sufficiently small \(\delta,\epsilon\ge0\), every feasible \(a\) with
\(\|a-a_*\|\le\delta\) and every \(\phi\) with
\(H(a,\phi)\ge C(a)-\epsilon\) satisfy
\begin{equation}\label{eq:crest-radius}
 d_{\mathbb T}(\phi,\Theta(a_*))
 \le B\bigl(\delta^{1/(m-1)}+\epsilon^{1/m}\bigr).
\end{equation}
\end{theorem}
\begin{proof}
The zero signed mean and positive peak exclude a constant waveform.
Near each active phase the sign is fixed. Multiplying either
\(C(a_*)\pm g(\theta,a_*)\) by \(e^{\ii d\theta}\) gives a nonzero
polynomial in \(e^{\ii\theta}\) of degree at most \(2d\). There are
finitely many zeros, each of order at most \(2d\), since this change
of variable has nonzero derivative. Nonnegativity gives even order.
On disjoint short arcs about the active phases, Taylor expansion
therefore gives \(C(a_*)-H(a_*,\phi)\ge c u^m\) for some common
\(c>0\), where \(u=d_{\mathbb T}(\phi,\theta_i)\le1\) and
\(\theta_i\) is the nearest active phase. The compact complement of
the open arcs has a positive gap. Uniform continuity thus confines
all the indicated near-maximizers to these arcs for small
\(\delta,\epsilon\).

Shrink the arcs and the design neighborhood if necessary so the
sign on each arc persists. The nonsingular rational response extends
smoothly to an open ball about \(a_*\). A bound \(L\) on the mixed
phase and design derivative of \(H\) there on these arcs gives
\[
 c u^m\le H(a_*,\theta_i)-H(a_*,\phi)
 \le H(a,\theta_i)-H(a,\phi)+L\delta u
 \le \epsilon+L\delta u .
\]
The middle estimate integrates the change of phase derivative along
the arc. Either \(cu^m\le2\epsilon\) or \(cu^m\le2L\delta u\),
which proves~\eqref{eq:crest-radius}.
\end{proof}

\decisionnote{Which crests should be tracked?}{After a small design
change, the highest crest can switch between distant phases that
previously tied. At a positive peak the theorem confines the search
to the union of neighborhoods of \emph{all} those phases, provided
the constants and range of validity are known. It does not identify
the best design. At zero the entire circle is active.}

Thus a local minimum of \(C\) is equivalent to requiring
\(C(a_*)\le\max_\phi H(a,\phi)\) for all nearby feasible designs,
with the maximum restricted to the union of arcs of radius
\(B\delta^{1/(m-1)}\) about \emph{all} old active phases:
the theorem with \(\epsilon=0\) captures every new maximizer.
For a unique active phase this gives~\eqref{eq:jin-local}. The same
holds if isometries of the circle preserving \(H(a,\cdot)\) for
every nearby design carry each old active phase to \(\theta_*\):
apply the corresponding isometry to a new maximizer. This covers
the repeated absolute crests in~\eqref{eq:single}. At zero peak
every phase is active and~\eqref{eq:jin-local} holds trivially.
The local estimate requires knowledge of the original active set
and its constants; by itself it does not certify a search on one arc.

\subsection{A subresonant example separating the two notions}
Consider three independent unit masses in dimensionless units with
\(\omega_0=1\), areas \((1-s,1+s)\), \(|s|\le1/2\), and
\[
 K=\operatorname{diag}(5-s,5+s,5),\qquad
 f=(\sqrt2\cos u,\sqrt2\sin u,\cos(2\theta-\pi/4))^\top,
 \qquad u=\theta-3\pi/8 .
\]
The variable springs have stiffness equal to their area in parallel
with fixed stiffness \(4\); the moving masses are fixed. The total
area is two and \(D_2\succeq I/2\). The first two powers sum to
\(\{(4+s)^{-1}-(4-s)^{-1}\}\sin(2u)\); the third is \(\cos4\theta\).
Consequently, writing \(w(\theta)=\cos(2\theta-\pi/4)\),
\[
 g(\theta,s)=\cos4\theta+\beta(s)w(\theta),\qquad
 \beta(s)=\frac{2s}{16-s^2}.
\]
The shift \(\theta\mapsto\theta+\pi/2\) reverses \(w\) alone. Hence
\[
 C(s)=\max_\theta\{|\cos4\theta|+|\beta(s)|\,|w(\theta)|\}
 \ge 1+|\beta(s)|/\sqrt2 .
\]
The unique optimum is \(s=0\), with value one. At each active phase
\(j\pi/4\), \(|w|=1/\sqrt2\), so a choice of sign of \(s\) reduces
the magnitude throughout a small fixed arc about that phase: the
two summands have opposite signs there and the first dominates.
No active pair at the optimum satisfies~\eqref{eq:jin-local}.
Moreover \(\min_s H(s,\theta)<1\) at every phase, using \(s=0\)
off the active set. Continuity and compactness give a strict
max--min gap.

Conversely, take \(s=1/2\), so \(\beta=4/63\). On
\([\pi/8,3\pi/8]\) the endpoint magnitudes are at most \(\beta\),
whereas the midpoint magnitude is \(1-\beta/\sqrt2\).
An interval maximizer is interior, with \(g<0\), since
\(\cos4\theta\le0\) there and a positive value cannot exceed \(\beta\).
Here \(w>0\). Reducing \(s\) increases the magnitude at that fixed
phase, giving a constrained local saddle and hence a local minimax
pair. Yet \(C\) strictly decreases when \(s\) is reduced toward zero:
\(\beta\) is strictly increasing and every maximizing phase in the
last display has \(|w|>0\), even at zero. Thus even a local saddle
can recommend an improvable design. The distinction persists with
positive dynamic stiffness and smooth signed power.

\section{Sequential design with a full-period oracle}\label{sec:iterative}

\subsection{Sources of error in discrete optimization}\label{sec:errors}
A small reported peak is meaningful only if we know what was
approximated. Four checks answer different questions.

\begin{description}[leftmargin=1.2em,style=nextline,itemsep=3pt]
\item[Time sampling.] The largest gap \(\Delta\) is an angle. The
associated error in watts is one-sided:
\(0\le C(a)-C_T(a)\le E_T(a)=\curv(a)\Delta^2/8\), where
\(\curv(a)=2\sum_{j=1}^{d}j^2|c_j(a)|\) bounds the curvature of
signed power. This is a bound for the waveform being sampled.
\item[Response and design approximation.] Inexact harmonic solves
can perturb the entire waveform; the residual allowance \(R\)
in Theorem~\ref{thm:transfer} widens both endpoints. A surrogate
\(\widetilde C(a)\) fitted across designs needs its own error bound.
If \(|\widetilde C-C|\le e\) everywhere on the same feasible set,
minimizing the surrogate globally can cost up to \(2e\) in true peak,
by comparison at the two minimizers. A finer time grid alone cannot
control that error.
\item[Search in the areas.] The step radius \(h\) limits how far a
proposal moves. It does not bound the distance to an optimum. A
certified lower bound \(L_T\) on the sampled minimum instead gives
the gap bound \(\rho=C_T(a)-L_T\); the full loss is at most
\(\rho+E_T(a)\) for an exact feasible evaluation.
\item[Choice of objective.] Positive work, shared peak power and
separate motor ratings answer different engineering questions.
Their disagreement is not a discretization error. Section~\ref{sec:metrics}
holds the catalogue fixed to isolate this choice.
\end{description}

\subsection{Choosing and checking the starting design}
A uniform allocation, a previous design or a solution obtained with a
reduced load can serve as the first proposal. An optional alternative
for an affine truss is the penalized relaxation in Appendix~\ref{sec:lift}.
The update rule below takes only areas as input from any of these sources.

Screen the proposed areas against~\eqref{eq:feasible}, including the
original mass and area restrictions, all active frequencies and any
full-load stress or displacement limits. If the proposed areas
fail a check, use a separately checked alternative or record the
repair and recheck every constraint. Recompute~\eqref{eq:velocity}
under the complete load. Only the original \(C\) is used from this
point on. The starting peak is an upper bound on \(v_*\), not a
certificate of stationarity or a lower bound on the optimal value.

\subsection{Phase ascent versus a maximization oracle}
For comparison, put \(\psi_\epsilon(a,\theta)=
\sqrt{g(\theta,a)^2+\epsilon^2}\). A simultaneous descent--ascent step
updates both variables from the current pair:
\[
 a^+=\Pi_{\A}(a-\alpha\nabla_a \psi_\epsilon(a,\theta)),\qquad
 \theta^+=(\theta+\beta\partial_\theta \psi_\epsilon(a,\theta))
 \bmod 2\pi .
\]
Here \(\Pi_\A\) denotes a nearest feasible point when a projection is
available. Alternation uses \(a^+\) in the second update. Neither
update searches every phase. In particular, ascent can follow one
local crest after a different one has become higher.

We use the distinction between local phase ascent and a maximization
oracle discussed by Jin, Netrapalli and Jordan~\cite{jin2020}.
We request a phase and sign with signed value at least \(L(a)\), and a valid
upper bound \(U(a)\) for the unsmoothed absolute peak over the whole
period. The oracle error at that phase is at most \(U(a)-L(a)\).
A mesh enclosure, a Gram upper bound paired with an attained value,
or isolation of all critical points can supply these numbers.
Appendix~\ref{sec:gramforms} gives two equivalent tests of a proposed
upper bound at fixed areas; Appendix~\ref{sec:grams} compares them
numerically. Neither test selects the areas.

\begin{algorithm}[htbp]
\caption{Two ways to respond to a design step}\label{alg:phase}
\begin{algorithmic}[1]
\REQUIRE A feasible pair \((a,\theta)\), positive steps \(\alpha,\beta\)
and smoothing \(\epsilon>0\); assume projection is available.
\STATE Form \(b=\Pi_{\A}(a-\alpha\nabla_a\psi_\epsilon(a,\theta))\).
\STATE \textbf{Alternating ascent:} set
\(\phi=(\theta+\beta\partial_\theta\psi_\epsilon(b,\theta))\bmod 2\pi\).
\STATE This returns a new pair \((b,\phi)\), with no bound on missed phases.
\STATE \textbf{Full-period alternative:} at the same \(b\), search the
circle for both signs of \(g\), enclosing \(C(b)\) by \([L(b),U(b)]\).
\STATE Accept \(b\) only if \(U(b)<L(a)\); otherwise refine or retain \(a\).
\end{algorithmic}
\end{algorithm}

\subsection{Practical choices for the grid and design step}\label{sec:parameters}
Allocate a tolerance \(\varepsilon>0\) to time sampling alone. For a
uniform mesh choose \(B\ge\curv(a)\) and set
\[
  T\ge\max\{1,\lceil\pi\sqrt{B/(2\varepsilon)}\rceil\},
  \qquad \Delta=2\pi/T .
\]
Use a common bound over the design set for a common guarantee.
In the dimensionless benchmark of Section~\ref{sec:benchmark},
\(\curv(s)=16/s+16/(1-s)\le256/3\) on \([1/4,3/4]\).
For \(\varepsilon=0.01\), 206 samples suffice; 256 leave an
allowance below \(0.00643\). A degree-only rule can miss a
harmonic entirely: at \(T=8\) every sample of \(\sin4\theta\)
on the unshifted grid vanishes. When intervals overlap, refine
the mesh before drawing a conclusion about a small difference.

Scale \(h\) to an admissible area range. In Section~\ref{sec:warm}
the initial \(40\,\mathrm{mm}^2\) is one sixth of the available
range. We halve it after rejection and use a \(0.01\,\mathrm{mm}^2\)
cutoff. These choices set the search resolution, not the error in
watts. Recheck every proposed endpoint, especially when the feasible
set is disconnected.

\subsection{Tied phases and constrained stationarity}\label{sec:local}
To see which gradients matter, consider temporarily a grid of
phases \(\theta_r\), \(0\le r<T\). Its epigraph problem is
\[
 \min_{a\in\A,z} z
 \quad\text{subject to}\quad
 \tau g(\theta_r,a)\le z,\qquad r=0,\ldots,T-1,\quad \tau=\pm1.
\]
Using every phase gives a semi-infinite program. A fixed mesh
restricts the constraint index set, as in discretization
methods~\cite{still2001}. Exchange and cutting-plane methods can
instead use a separation oracle to add violated constraints to a
finite problem~\cite{zhang2010,oustry2025}. Here an attained value
above \(z\) identifies a violation, and \(U(a)\le z\) verifies every
phase. We use these tests to compare designs rather than to solve a
succession of finite master problems. The phase constraints need not
be convex in the areas, so convex exchange guarantees do not apply.

For a finite grid one may instead minimize each \(|g(\theta_r,a)|\)
on the closed region where it dominates all other samples and take
the smallest attained minimum over nonempty regions. Those regions
cover \(\A\), including ties, and their objectives equal \(C_T\)
there. This exact decomposition can multiply the number of
nonconvex subproblems.

On a convex \(\A\), a local minimizer \(a_*\) necessarily satisfies
\begin{equation}\label{eq:active}
 0\in\operatorname{conv}
 \{\tau\nabla_a g(\theta,a_*):\tau g(\theta,a_*)=C(a_*),\
 \tau=\pm1\}+N_{\A}(a_*).
\end{equation}
Here \(N_{\A}(a_*)=\{p:p^\top(a-a_*)\le0\ \forall a\in\A\}\).
Indeed, for a direction \(w\), the one-sided directional derivative
is the maximum of \(\tau\nabla_a g^\top w\) over active pairs.
The lower inequality follows by retaining an active pair; for the
upper inequality take a convergent subsequence of maximizing pairs
at \(a_*+s w\) as \(s\downarrow0\). Its limit is active, and the
gradient is continuous locally. Separation of the compact convex
hull from \(-N_{\A}\) would give a tangent direction with strictly
negative derivative. By continuity of this maximum in the direction,
a nearby feasible chord would then give strict descent, contradicting
local minimality. For smooth
constraint descriptions under a constraint qualification, the normal
term includes the mass multiplier times \(q\), active inequality
gradients with nonnegative multipliers, and equality gradients with
free multipliers. Equation~\eqref{eq:active} is not a test for
optimality on a discrete catalogue.

For sensitivity at one phase put
\(z_k=k\omega_0(Y_k\cos k\theta-X_k\sin k\theta)\) and solve
\(D_k^\top\lambda_k=f(\theta)\). Differentiating the response systems
gives the adjoint expression
\[
 \partial_{a_\ell}g=-\sum_{k\in\harm}
 \lambda_k^\top(\partial_{a_\ell}D_k)z_k ;
\]
see also Ma et al.~\cite[Appendix~D]{ma2025}. A single active
gradient can miss another tied peak. A local design yields an upper
bound on \(v_*\); even exact time maximization supplies no lower
bound for the design problem.

\paragraph{A scaling obstruction.}
If \(K\) and \(M\) are homogeneous of degree one and the force is
fixed, \(g(\theta,\lambda a)=g(\theta,a)/\lambda\). Differentiating
at \(\lambda=1\) gives
\(a^\top\nabla_a(g^2)=-2g^2\). Thus setting the unconstrained area
gradient of \(g^2\) to zero selects only zero-power phases. Every
design has one by continuity and zero signed mean. Under only lower
area bounds, a mass budget and scalable stiffness and mass floors,
any positive-peak local optimum must exhaust the budget: a small
increase in scale otherwise improves it. Fixed equipment or fixed
ties break this homogeneity.

\subsection{Testing a proposed change of areas}
Let \(p\) be a feasible search direction or a direction computed
before projection. For example, a multi-peak variant can minimize
\(\max_i w_i^\top p+\|p\|^2/(2\alpha)\) over a local convex step
set, with \(w_i=\tau_i\nabla_a g(\theta_i,a)\) for all identified
active pairs. For instance, in a continuous version of the four-bay
problem of Section~\ref{sec:four}, a transfer of area between two bays
can decrease one active peak and increase another. For two tied phases
a step is a strict first-order descent step only if both signed slopes
are negative. One can enforce the fixed total area with
\(\sum_i p_i=0\) and include area bounds in the step set. A negative
model value predicts descent only for the included pairs. An omitted
phase can become critical, and a stress or frequency limit can rule
out the step. Recheck both feasibility and the full waveform at the
trial. The four-bay experiment itself uses a discrete catalogue.

In the one-variable experiments we instead use the sign of a derivative
at a phase returned by the full-period search for the reference
rule. Section~\ref{sec:scalar} also tests polling and secant steps.
Only the subsequent comparison of peak intervals decides acceptance.
Algorithm~\ref{alg:update} describes the single-trial rule. For polling,
try the remaining directions before halving \(h\), counting each nonzero
proposal against the same cap.

\begin{algorithm}[htbp]
\caption{Sequential refinement with a full-period comparison}
\label{alg:update}
\begin{algorithmic}[1]
\REQUIRE Feasible start \(a\), trial length \(h>0\), cutoff \(h_{\min}\),
trial cap \(J\); original load and feasible set.
\STATE Recompute the physical response and enclose \(C(a)\) by \([L(a),U(a)]\).
\FOR{\(j=1,\dots,J\)}
 \IF{\(h<h_{\min}\)} \STATE Stop. \ENDIF
 \STATE Use the chosen proposal rule to take a step of length at most \(h\);
 project where applicable.
 \STATE If the step vanishes, stop. If the trial \(b\) fails a feasibility
 check, halve \(h\) and continue.
 \STATE Recompute the full response at \(b\) and enclose \(C(b)\).
 \STATE If the intervals overlap, optionally tighten them within the
 oracle budget.
 \IF{\(U(b)<L(a)\)}
  \STATE Replace \(a\) and its oracle data by \(b\) and its data; retain \(h\).
 \ELSE
  \STATE Retain \(a\) and halve \(h\).
 \ENDIF
\ENDFOR
\RETURN The incumbent and its full-period enclosure.
\end{algorithmic}
\end{algorithm}

For valid intervals the accepted decrease is at least
\(L(a)-U(b)>0\), since \(C(b)\le U(b)<L(a)\le C(a)\).
This argument is independent of how the trial was generated.
A failed comparison need not disprove improvement, and acceptance
does not imply that another improving step exists. A small step or a
trial cap is a stopping rule, not a stationarity test. Projection,
normalization and the rejection rule also preclude directly invoking
the smooth oracle guarantees of~\cite[Thm.~31]{jin2020}: the exact
absolute payoff can have kinks, the design domain need not be
convex, and the update is not their oracle iteration. Their bound concerns
an expected squared gradient norm of a Moreau envelope at a randomized
iterate, not a global design gap or convergence of the areas.

\section{Time sampling and design loss}\label{sec:pw}

For any phase mesh \(\theta_0<\cdots<\theta_T=\theta_0+2\pi\) of
maximum spacing \(\Delta\), the last point duplicates the first modulo
\(2\pi\). Define
\[
 C_T(a)=\max_{0\le r<T}|g(\theta_r,a)|,\qquad
 v_T=\min_{a\in\A} C_T(a),\qquad
 \curv(a)=2\sum_{j=1}^{d}j^2|c_j(a)|.
\]
The mesh is fixed when defining \(v_T\). A uniform grid has
\(\Delta=2\pi/T\). Differentiating~\eqref{eq:series} twice shows that
\(\|\partial_\theta^2 g\|_\infty\le \curv(a)\). With a physical time
step instead, the curvature bound is \(\omega_0^2\curv\).
Neither calculation requires derivatives of \(|g|\) at a zero.

\begin{theorem}[Peak interval and design loss]\label{thm:loss}
Under \ref{ass:load}--\ref{ass:set}, set \(E_T(a)=\curv(a)\Delta^2/8\) and \(U_T(a)=C_T(a)+E_T(a)\). Then
\begin{equation}\label{eq:interval}
 C_T(a)\le C(a)\le U_T(a),\qquad v_T\le v_* .
\end{equation}
If \(\widehat a\in\A\) and \(L_T\le v_T\), then
\begin{equation}\label{eq:sample-design-gap}
 0\le C(\widehat a)-v_*\le
 \underbrace{C_T(\widehat a)-L_T}_{\text{sampled optimization gap bound}}
 +\underbrace{E_T(\widehat a)}_{\text{time sampling bound}}.
\end{equation}
In particular, a global sampled minimizer incurs a design loss of at
most its own sampling bound.
\end{theorem}
\begin{proof}
On a mesh interval \([\alpha,\beta]\), let \(I g\) join the two
signed endpoint values. Taylor expansion about an interior phase
\(\theta\) cancels the first derivatives in the affine combination,
giving the classical interpolation estimate
\[
 |g(\theta,a)-I g(\theta,a)|
 \le \tfrac12\curv(a)(\theta-\alpha)(\beta-\theta)
 \le E_T(a).
\]
The magnitude of an affine function is convex, so its maximum on
each interval occurs at an endpoint and \(\|I g\|_\infty=C_T(a)\).
Sampling gives the lower bound and the triangle inequality the upper
bound. Taking minima gives \(L_T\le v_T\le v_*\). Subtracting \(L_T\)
from the upper endpoint proves~\eqref{eq:sample-design-gap}.
\end{proof}

For \(\curv(a)>0\), \(\Delta<\sqrt{8\varepsilon/\curv(a)}\)
suffices for a peak error below \(\varepsilon\); when \(\curv=0\)
the peak is exact on every grid. A bound uniform in \(a\) follows
by replacing \(\curv(a)\) by its maximum on \(\A\). In practice
the coefficient sum is often conservative. It is computable before
the time search and can be updated separately for each design.

A phase attaining the sampled magnitude is an approximate maximizer
with absolute error at most \(E_T(a)\). At two feasible designs,
\(C_T(a_{\rm trial})+E_T(a_{\rm trial})<C_T(a)\) is therefore
sufficient for a strict decrease in exact arithmetic. A validated
implementation must also enclose errors in the coefficients and in
the sample evaluations. In contrast, changing the load changes \(g\)
itself: if \(\tilde g\) is a truncated waveform, the additional peak
error is at most \(\|g-\tilde g\|_\infty\), which need not tend to
zero with \(\Delta\). A local sampled objective is not a lower bound
on \(v_T\).

\subsection{Transferring accuracy between designs}\label{sec:transfer}
The response equations give a computable allowance for reusing
information from a previous design, even if the segment between
two designs crosses a singularity. Set
\(A_f=\|F_0\|+\sum_{k\in\harm}(\|F_k\|+\|G_k\|)\) and write
\(X_k(a),Y_k(a)\) for the exact solutions at \(a\).

\begin{theorem}[Change of design and error in the solves]\label{thm:transfer}
For feasible \(a,b\), let \(E_k=D_k(b)-D_k(a)\). Then
\[
 |C(b)-C(a)|\le\|g(\cdot,b)-g(\cdot,a)\|_\infty
 \le A_f\omega_0\sum_{k\in\harm}\frac{k}{\eta_k}
 \bigl(\|E_k X_k(a)\|+\|E_k Y_k(a)\|\bigr).
\]
If approximate solves at \(b\) have residuals \(r_k^X,r_k^Y\)
in the original equations, replacing the two products on the right
by these residuals gives an error bound \(R\) between the exact
and computed waveforms. For exact evaluation of the approximate
series on a mesh, the true peak belongs to
\[
 [\max(0,\widetilde C_T-R),\
   \widetilde C_T+\widetilde{\curv}\Delta^2/8+R].
\]
\end{theorem}
\begin{proof}
Subtract the two response equations to obtain
\(D_k(b)(X_k(b)-X_k(a))=-E_kX_k(a)\) and similarly for \(Y_k\).
The inverse bound, the velocity formula and \(\|f\|\le A_f\)
give the uniform estimate. The reverse triangle inequality for the
supremum norm gives the peak estimate. Subtracting the approximate
equation from the exact one instead leaves its residual as right-hand
side. Apply Theorem~\ref{thm:loss} to the approximate signed series
and enlarge both endpoints by this uniform error.
\end{proof}

Here \(\widetilde{\curv}\) is computed from the approximate
coefficients; retain any spurious constant term when sampling.
Bounds for residuals, margins and arithmetic in Fourier evaluation
are required before using this as a machine certificate.
Since the polynomial \(D_k\) are Lipschitz on a bounded box containing
\(\A\) and the responses are uniformly bounded on \(\A\),
the first estimate also proves Lipschitz continuity of \(C\) on
\(\A\), without requiring convexity of that set.

\paragraph{Local refinement of the time grid.}
Let \(p,q\) be the signed endpoint values on an arc of length \(h\)
and let \(B\) bound the absolute phase curvature there. The arc
maximum is at most
\[
 \max_{\tau=\pm1}\max_{0\le u\le1}
 \{\tau[(1-u)p+uq]+\tfrac12 Bh^2u(1-u)\}.
\]
This follows from the pointwise interpolation remainder in the
proof of Theorem~\ref{thm:loss}. For \(B>0\) the inner optimum is
\(1/2+\tau(q-p)/(Bh^2)\) clipped to \([0,1]\), by differentiation;
for \(B=0\) use the endpoints. This upper bound never exceeds
\(\max(|p|,|q|)+Bh^2/8\). Bisect a largest-upper-bound arc until
the largest bound is within \(\varepsilon>0\) of the largest
sampled magnitude. With exact samples and a common finite curvature
bound this terminates: every split has
\(Bh^2/8>\varepsilon\), so only finitely many levels of the
bisection trees can be split. This refines phases within one design;
Algorithm~\ref{alg:prune} instead refines a common grid for surviving
designs.

\paragraph{Which sequences converge?}
For \(T\) equispaced phases and \(\curv\le B\), a positive integer
\(T\ge\pi\sqrt{B/(2\varepsilon)}\) suffices for allowance
\(\varepsilon\). If along a sequence the maximum mesh width and
the certified sampled optimization gap both vanish, then
\eqref{eq:sample-design-gap} and bounded curvature imply convergence
of the true peaks to \(v_*\). Compactness and continuity make every
cluster point optimal, so the distance to the optimizer set tends
to zero (otherwise take a convergent subsequence bounded away from
it). Uniqueness then implies convergence of areas. Conversely,
even exact minimizers can alternate between the two catalogue
choices at \(t=1\) in Section~\ref{sec:continuity}. For an infinite
sequence of accepted steps, monotonicity and nonnegativity give
only convergence of the peak values and equality of that limit at
all cluster points. For example, \(D=1+a\), \(a\in[0,1]\), unit
cosine forcing and unit frequency give \(C=1/[2(1+a)]\).
The strictly improving sequence \(a_j=(1-2^{-j})/2\) tends to
an interior point with negative derivative. Thus even exact strict
descent does not suffice for stationarity.

\paragraph{A lower bound from one phase.}
For a fixed phase \(\vartheta\) and sign \(\tau\in\{-1,1\}\), let
\(\phi(a)=\tau g(\vartheta,a)\). Since \(\phi(a)\le C(a)\) for all designs,
\[
 L\le\inf_{a\in\A}\phi(a)\quad\Longrightarrow\quad
 0\le C(\widehat a)-v_*\le U(\widehat a)-L
\]
for any feasible \(\widehat a\) with \(U(\widehat a)\ge C(\widehat a)\).
On a finite catalogue, \(\min_{a\ne\widehat a}|g(\vartheta,a)|>U(\widehat a)\)
over feasible rivals suffices for unique optimality. The phase may be
chosen after finding the candidate. It need not maximize power at
any rival. Failure of this test leaves the comparison unresolved.
Unlike a gradient at a single phase, the bound compares all designs.

\paragraph{Truncation of the prescribed load.}
Write \(f=f_R+f_O\) and \(v=\dot x=v_R+v_O\) for the retained and
omitted components at the same design. If \(A_R,A_O\) bound the
suprema of the two force norms and \(V_R,V_O\) those of the
velocities, expansion and Cauchy--Schwarz give
\[
 |C-C_R|\le A_OV_R+(A_R+A_O)V_O,\qquad C_R=\max_\theta|f_R^\top v_R|.
\]
For either group \(S\), take \(A_S\) as the sum of the Euclidean
norms of its cosine and sine amplitudes (including any constant), and
\(V_S=\sum_{k\in S,\,k>0} k\omega_0(\|F_k\|_2+\|G_k\|_2)/\eta_k\).
For a cutoff \(m_c\), retain orders \(0\le k\le m_c\) and omit
\(m_c<k\le N\). The displayed error thus vanishes for \(m_c\ge N\);
for a fixed truncated waveform, refining its phase grid only reduces
its interpolation error. If instead one truncates the \emph{power}
series~\eqref{eq:series} at degree \(p\), the absolute peak error is
at most \(2\sum_{j=p+1}^d |c_j|\) by conjugate symmetry. This is not
a bound for deleting the same orders from the force.
Both load sums above follow from the triangle inequality and inverse bounds.
They require control of the omitted dynamic matrices, not merely small
force coefficients. If the right side is bounded by \(\epsilon\)
uniformly on a common feasible set, a global minimizer of \(C_R\)
has full-load loss at most \(2\epsilon\), by applying the bound at
both minimizers. A reduced-load feasibility screen is not sufficient.

\subsection{Eliminating designs on a finite catalogue}
Suppose the feasible set is finite. For any choice \(a_*\), define
the separation
\begin{equation}\label{eq:sep}
 S_T(a_*)=\min_{a\in\A,\ a\ne a_*}C_T(a)-U_T(a_*).
\end{equation}
If \(S_T(a_*)>0\), then \(a_*\) uniquely minimizes the continuous
peak over this catalogue. A nonpositive value does not resolve the
ranking. More generally, a candidate whose lower bound exceeds
\emph{any} feasible upper bound cannot be optimal. This allows the
next grid to be restricted to overlapping candidates.

\begin{algorithm}[htbp]
\caption{Full-load screening and peak comparison on a catalogue}\label{alg:prune}
\begin{algorithmic}[1]
\REQUIRE Catalogue \(\mathcal D\), original load and constraints,
\(T=32\), cap \(T_{\max}=8\,192\), numerical guard \(\gamma=10^{-6}\) W.
\STATE Initialize the feasible list \(R\) and unresolved list \(Z\) as empty.
\FOR{each entry \(a\in\mathcal D\)}
 \STATE Check areas, mass and spectral margins; discard only proven violations.
 \STATE If the solves are admissible, test the full-load response limits,
 refining ambiguous bounds independently of the objective grid.
 \STATE Add feasible entries to \(R\), undecided entries to \(Z\).
\ENDFOR
\IF{\(Z\ne\varnothing\)} \RETURN Unresolved screening, with \(R,Z\). \ENDIF
\IF{\(R=\varnothing\)} \RETURN No feasible entry. \ENDIF
\LOOP
 \FOR{each \(a\in R\)}
   \STATE Evaluate signed power at \(2\pi r/T\), \(r=0,\ldots,T-1\).
   \STATE Set \(l_a=C_T(a)-\gamma\), \(u_a=U_T(a)+\gamma\).
 \ENDFOR
 \STATE \(u\gets\min_{a\in R}u_a\);
 \(R\gets\{a\in R:l_a\le u\}\).
 \IF{\(|R|=1\) or \(T=T_{\max}\)}
  \RETURN \(R\) and \([\min_{a\in R}l_a,u]\).
 \ENDIF
 \STATE \(T\gets2T\).
\ENDLOOP
\end{algorithmic}
\end{algorithm}

Once feasibility is resolved, every minimizer survives each pass
by~\eqref{eq:interval}; strict
rejection retains ties. The returned interval contains \(v_*\) in
exact arithmetic. With a unique minimizer the smallest positive
gap to a competitor is some \(\delta>0\). Once
\(2\max_{a\in\A}E_T(a)+2\gamma<\delta\), all competitors have
been removed. This guarantees termination without a cap when
\(\gamma=0\); a cap or guard can leave an unresolved set. No phase
is advanced by local ascent, and no smoothing or choice among tied
peak phases is required. The guard cushions numerical comparisons;
it is not a verified bound on roundoff.

Feasibility is assessed separately. For a vector trace \(y\), the
same interpolation argument with Euclidean norms bounds
\(\max_\theta\|y(\theta)\|_2\) by the largest sampled norm plus
\(\Delta^2\sum_j j^2\|\widehat y_j\|_2/8\), summing over signed
indices. A limit is met if the upper endpoint is below it, violated
if a sample exceeds it, and otherwise requires refinement. Coarse
objective grids must not relax a stress or displacement limit.

\paragraph{Why evaluate designs directly?}
A polynomial approximation to the peak as a function of its Fourier
coefficients could be reused across designs. Appendix~\ref{sec:surrogate}
explains the trade-off. A tensor Bernstein approximation needs up to
\((r+1)^{2d}\) peak evaluations at coordinate degree \(r\). The alternative
joint and marginal hierarchy controls an integral error, which need not
control even one point of a finite catalogue of zero box measure. Direct
phase bounds give the pointwise accuracy needed for elimination.

\FloatBarrier
\section{Design examples and verification}\label{sec:numerical}
We report full-period absolute peak power unless a sampled or
reduced-load value is identified. Table~\ref{tab:verification}
distinguishes bounds on an individual design from statements about
all feasible designs. A search ending at a small step or a trial cap
does not establish stationarity.

\begin{table}[htbp]
\centering
\caption{Questions and evidence by example. Numerical checks use double precision;
their interpolation and residual estimates do not enclose roundoff.}
\label{tab:verification}
\small\renewcommand{\arraystretch}{1.13}\setlength{\tabcolsep}{4pt}
\begin{tabularx}{\linewidth}{@{}>{\raggedright\arraybackslash}p{.218\linewidth}>{\raggedright\arraybackslash}p{.307\linewidth}>{\raggedright\arraybackslash}X@{}}
\toprule
Model & Research question & Verification level\\
\midrule
Two modes (\S\ref{sec:benchmark}) & Can a coarse grid select the wrong design? & Analytic optimum and numerical losses on successive grids.\\
Two-tone truss (\S\ref{sec:warm}) & How close are the returned areas to optimal performance? & Rational root isolation and a global lower bound enclose the optimum and bound each loss.\\
Portal frame (\S\ref{sec:portal}) & What if the worst phase moves? & Grid and modal checks show improvement over uniform sizing; no global bound.\\
Scalar searches (\S\ref{sec:scalar}) & How does the proposal rule affect progress? & Matched trials on both structures; design loss bounded only for the truss.\\
Four-bay truss (\S\S\ref{sec:four}--\ref{sec:metrics}) & Can the grid separate rivals? Does the objective change the winner? & Numerical separation with curvature bounds on the screened catalogue only.\\
Rotating load (\S\S\ref{sec:zero}--\ref{sec:sqp}) & Is zero attainable? What motion remains near zero? & Contraction proves existence. Exact replay and endpoint checks are separate from numerical modal estimates.\\
Fixed trusses (App.~\ref{sec:grams}) & Do the peak tests agree? & Numerical grid and Gram comparison for two allocations under a different load.\\
\bottomrule
\end{tabularx}
\end{table}
\FloatBarrier

\subsection{A two-mode benchmark with an exact optimum}\label{sec:benchmark}

Consider the dimensionless system
\[
 M(a)=\begin{bmatrix}a_1&0\\0&a_2\end{bmatrix},\qquad
 K(a)=\begin{bmatrix}\tfrac32 a_1&0\\0&5a_2\end{bmatrix},\qquad
 f(\theta)=\begin{bmatrix}2\cos\theta\\\cos(2\theta)\end{bmatrix}
\]
with \(a_1,a_2\geq1/4\) and \(a_1+a_2\leq1\).
Here \(\omega_0=1\), so \(t=\theta\) numerically.
The diagonal entries of \(D_1\) are
\((a_1/2,4a_2)\), and those of \(D_2\) are \((-5a_1/2,a_2)\).
Consequently \(\sigma_{\min}(D_1)\ge1/8\) and
\(\sigma_{\min}(D_2)\ge1/4\), so this example is on the nonsingular domain, outside the below-resonance SDP domain: \(D_2\) is indefinite. Scaling both areas up to
the mass limit reduces the power at every time where it is nonzero.
We may therefore write \(a_1=s\), \(a_2=1-s\), \(1/4\leq s\leq3/4\).
By~\eqref{eq:velocity}, the signed power is
\begin{equation}\label{eq:benchmark-power}
 g(\theta,s)=-\frac{4}{s}\sin(2\theta)-\frac{1}{1-s}\sin(4\theta).
\end{equation}

\paragraph{Continuous solution.}
At \(\theta=\pi/6\), both sine factors equal \(\sqrt3/2\). Hence
\begin{equation}\label{eq:benchmark-lower}
 C(s)\geq\frac{\sqrt3}{2}
 \left(\frac4s+\frac{1}{1-s}\right)\geq\frac{9\sqrt3}{2},
\end{equation}
where the second inequality follows from Cauchy--Schwarz, with
equality only at \(s=2/3\). To check that the first inequality is
also tight there, put \(A=4/s\), \(B=1/(1-s)\) and \(x=\cos(2\theta)\).
For a fixed \(|x|\), the nonnegative choice maximizes
\(|A+2Bx|\). Thus
\begin{equation}\label{eq:benchmark-peak}
 \begin{aligned}
 C(s)&=\max_{0\leq x\leq1}\sqrt{1-x^2}\,(A+2Bx)
       =\sqrt{1-x_s^2}\,(A+2Bx_s),\\
 x_s&=\frac{4B}{A+\sqrt{A^2+32B^2}} .
 \end{aligned}
\end{equation}
Indeed, the derivative has the sign of \(2B-Ax-4Bx^2\), which
changes sign once in \((0,1)\). At \(s=2/3\) we have \(x_s=1/2\).
The unique optimal allocation is therefore \((2/3,1/3)\), with
\(v_*=9\sqrt3/2\approx7.794229\).

\begin{figure}[htbp]
\centering\includegraphics[width=\linewidth]{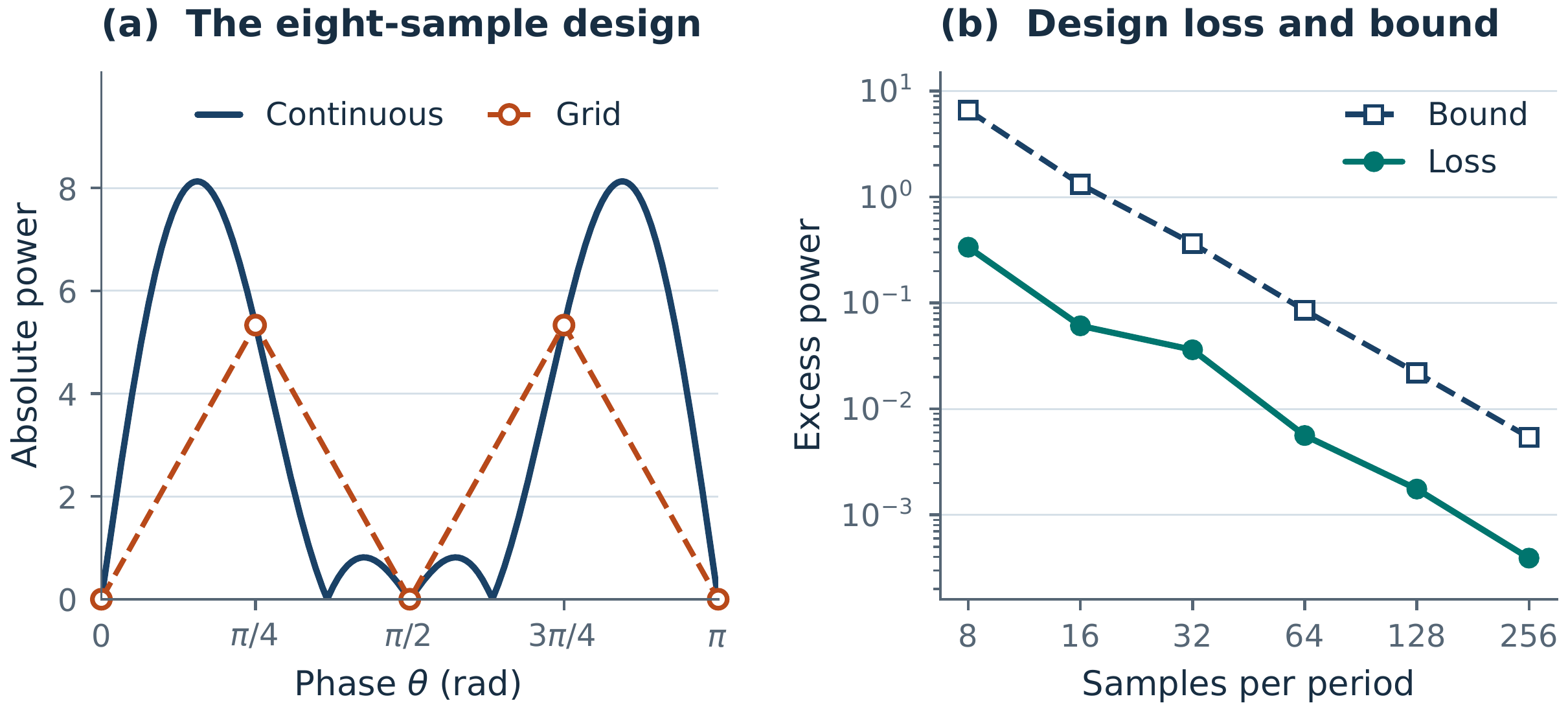}
\caption{Two-mode benchmark. (a) Absolute power at the eight-sample
optimum \((3/4,1/4)\). The waveform repeats after \(\pi\). The largest
sample is \(5.3333\), versus a continuous peak of \(8.1303\).
(b) Loss at the sampled optimum and its curvature bound on logarithmic
axes. Both panels use dimensionless power.}
\label{fig:sampling}
\end{figure}

\paragraph{What the mesh misses.}
For \(T=8\) equal subintervals, every sample time \(m_j=2\pi j/T\)
satisfies \(\sin(4m_j)=0\). The sampled objective reduces to \(4/s\),
so its minimum occurs at \(s=3/4\). The reported grid value is then
\(16/3\), but the continuous peak at that design is \(8.130275\).
Figure~\ref{fig:sampling} shows how the grid misses the peak.
Changing the areas to compensate for this sampling pattern increases
the true peak by \(4.31\%\) relative to the optimum.

\paragraph{Global solution of the sampled problem.}
For a multiple of eight, symmetry reduces the grid search to
\(0\le m_j\le\pi/4\). Reflection about \(\pi/4\) keeps
\(\sin(2\theta)\) unchanged and reverses \(\sin(4\theta)\); the larger
magnitude occurs where both terms have the same sign. The remaining
half of the period follows by reflection and periodicity. On the
reduced grid each nonzero sample gives a convex function
\[
 F_j(s)=\frac{p_j}{s}+\frac{q_j}{1-s},\qquad
 p_j=4\sin(2m_j),\quad q_j=\sin(4m_j).
\]
The maximum of these functions can have a minimum at an endpoint,
at a stationary point of one active curve, or where two active
curves meet. The stationary point is
\(\sqrt{p_j}/(\sqrt{p_j}+\sqrt{q_j})\) when interior.
Each pairwise intersection is found by multiplying \(F_i=F_j\)
by \(s(1-s)>0\), leaving a linear equation. Enumerating the feasible
candidates gives a global sampled minimum without an iterative solver.

\newcommand{\meshrows}{%
8 & 0.750000 & 5.333333 & 8.130275 & 0.3360460 & 6.579736 \\
16 & 0.627115 & 7.192013 & 7.855113 & 0.0608847 & 1.318948 \\
32 & 0.695688 & 7.635658 & 7.830378 & 0.0361497 & 0.364214 \\
64 & 0.654856 & 7.755588 & 7.799842 & 0.0056136 & 0.085287 \\
128 & 0.673180 & 7.784451 & 7.795982 & 0.0017529 & 0.021904 \\
256 & 0.663569 & 7.791799 & 7.794620 & 0.0003909 & 0.005397 \\
}

\begin{table}[htbp]
\centering
\caption{Uniform-grid optimization of~\eqref{eq:benchmark-power} (dimensionless).
The last two columns compare the design loss with the sampling
term in~\eqref{eq:sample-design-gap}. Enumeration makes the sampled
optimization term zero.}
\label{tab:grid}
\small
\setlength{\tabcolsep}{6pt}
\begin{tabular}{@{}rrrrrr@{}}
\toprule
\(T\)&\(s_T\)&\(v_T\)&\(C(s_T)\)&
\(C(s_T)-v_*\)&Bound\\
\midrule
\meshrows
\bottomrule
\end{tabular}
\end{table}

For Table~\ref{tab:grid} we used
\(\|\partial_\theta^2g(\cdot,s)\|_\infty\leq 16/s+16/(1-s)\)
and \(\Delta=2\pi/T\). The sampled optima increase monotonically
because the grids are nested. The chosen areas, however, alternate
around \(2/3\). At \(T=256\), the continuous design loss is about
\(0.000391\), below the computed bound of \(0.005397\). Across the
six grids, the bound is between 10.1 and 21.7 times the loss.
The accompanying script \texttt{benchmark.py} reproduces the table
and checks each sampled maximum against the full grid.

\FloatBarrier
\begin{figure}[htbp]
\centering\includegraphics[width=\linewidth]{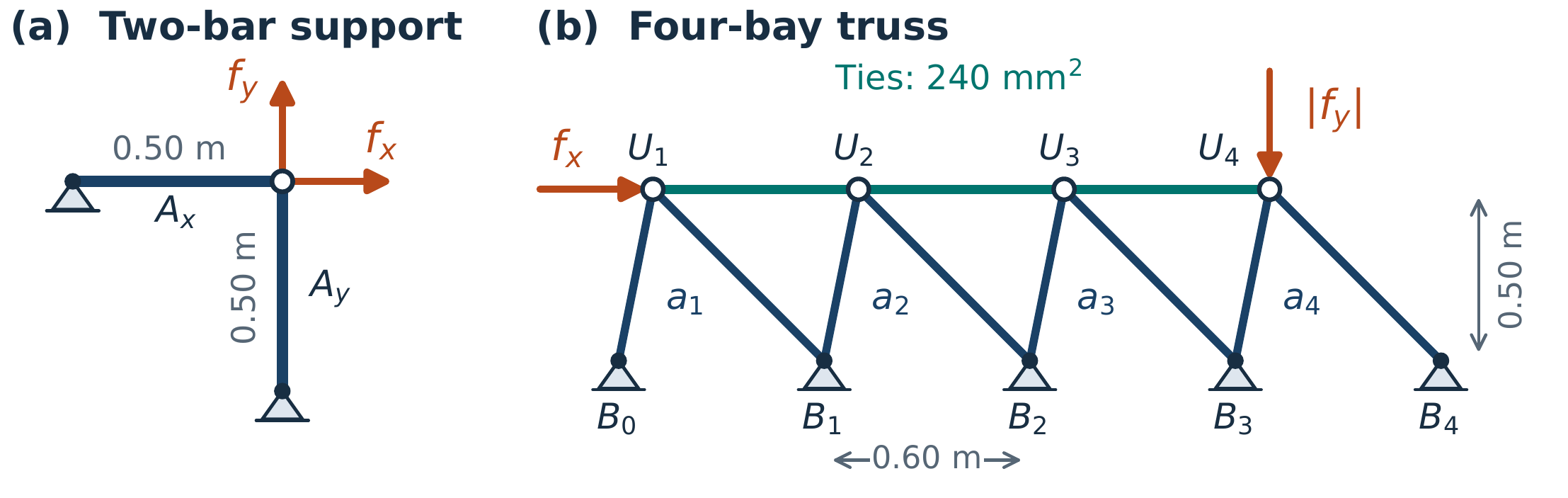}
\caption{Truss geometry (lengths in m, areas in \(\mathrm{mm}^2\)).
Open circles denote free joints and triangles fixed pins. (a) The
two-tone test varies \(A_x\) and \(A_y\) at fixed total mass.
(b) The pulse experiment varies one area per pair of legs;
the ties have fixed area. The downward arrow shows the magnitude
of the nonpositive pulse \(f_{U_4,y}\).}\label{fig:models}
\end{figure}
\subsection{Two-tone truss: refinement and a global bound}\label{sec:warm}
The bars in Figure~\ref{fig:models}(a) meet at the origin and are
pinned at \((-0.5,0)\) and \((0,-0.5)\) in metres. Both have
\(E=70\)~GPa and \(\rho=2700\,\mathrm{kg/m^3}\). Write \(s=A_x\),
\(A_y=400-s\) in \(\mathrm{mm}^2\), with \(80\le s\le320\).
The mass is 0.54~kg; lumping half of each bar at the free joint gives
\(M=0.27I\)~kg. There is no equipment mass. The force is
\begin{equation}\label{eq:seedforce}
 f(\theta)=10^4\left[
 \begin{pmatrix}0.4\\1.5\end{pmatrix}\cos\theta+
 \begin{pmatrix}0.9\\0.3\end{pmatrix}\cos2\theta\right]\ \mathrm N,
 \qquad \theta=1000t .
\end{equation}
Use force, stiffness and angular frequency scales \(10^4\)~N,
\(10^7\)~N/m and \(10^3\)~rad/s; the power scale is \(10^4\)~W.
The dimensionless dynamic matrices are
\[
 \mathsf D_k(s)=0.014\,\operatorname{diag}(s,400-s)-0.027 k^2 I,
 \qquad k=1,2.
\]
Both satisfy \(\mathsf D_k\succeq1.012 I\) throughout the interval.
There are no additional stress or displacement limits.

\paragraph{Full-period comparison.}
Write \(z=\cos\theta\). The signed power is
\(-10^4\sin\theta\,P(s,z)\) in watts. Pairing the force in each
coordinate with the corresponding velocity gives the cubic
\begin{equation}\label{eq:cubic}
 P(s,z)=\sum_{(A,u,v)}\big[uz+v(2z^2-1)\big]
 \left(\frac{u}{0.014A-0.027}+\frac{4vz}{0.014A-0.108}\right),
\end{equation}
where the triples are \((s,0.4,0.9)\) and \((400-s,1.5,0.3)\).
The endpoints \(z=\pm1\) give zero power. All nonzero extrema occur
at roots of \((1-z^2)\partial_zP-zP=0\) in \([-1,1]\).
For each rational trial we isolate these roots in rational intervals
of width at most \(10^{-19}\). On an interval with midpoint \(m\) and
radius \(r\), a lower bound on the scaled peak is the attained value
\(\sqrt{1-m^2}|P(s,m)|\). An upper bound on the magnitude at its root is
\[
 \sqrt{1-\max(0,|m|-r)^2}\,
 \left(|P(s,m)|+r\sum_{j=1}^3 j\,|[z^j]P(s,z)|\right).
\]
Here \([z^j]P\) denotes a coefficient; the sum bounds \(|\partial_zP|\)
by the triangle inequality. We bound square roots by integer arithmetic
on a \(10^{-20}\) lattice. Taking maxima and scaling back to watts gives
intervals narrower than \(10^{-9}\)~W in every comparison.

\paragraph{Sequential updates.}
We start at uniform sizing and, in a separate run, at the rounded
areas from the penalized relaxation in Appendix~\ref{sec:lift}.
That appendix derives a starting design; the bound on the physical
optimum below uses the original response equations. Both starts pass the original
area, mass and dynamic restrictions. Neither requires repair. We
recompute both starting peaks under~\eqref{eq:seedforce}. For each
proposal we use the midpoint of the winning root interval, which is
separated in value from all other candidates. We differentiate the
attained magnitude along \((1,-1)\) and move opposite its derivative's
sign, clipping \(s\) to \([80,320]\). Reflection gives the same magnitude
derivative at the two corresponding phases. Starting with
\(h=40\,\mathrm{mm}^2\), we halve only after rejection and stop below
\(0.01\,\mathrm{mm}^2\) or after 60 trials. Both runs stopped at
\(h=0.009765625\). Every acceptance used strict interval separation.

\begin{table}[htbp]
\centering
\caption{Full-load refinement from two starts. Areas are in
\(\mathrm{mm}^2\); powers are full-period absolute peaks in W.
The vertical area is \(400-A_x\). Powers are rounded for display.}\label{tab:starts}
\small\setlength{\tabcolsep}{5pt}
\begin{tabular}{@{}lrrrrr@{}}
\toprule
Start & Initial \(A_x\) & Initial peak & Final \(A_x\) & Final peak & Decrease\\
\midrule
Uniform & 200.000000 & 11907.1213 & 189.23828125 & 11869.5080 & 0.316\%\\
Penalized & 182.073704 & 11886.3498 & 189.24167275 & 11869.5080 & 0.142\%\\
\bottomrule
\end{tabular}
\end{table}

\begin{figure}[htbp]
\centering\includegraphics[width=\linewidth]{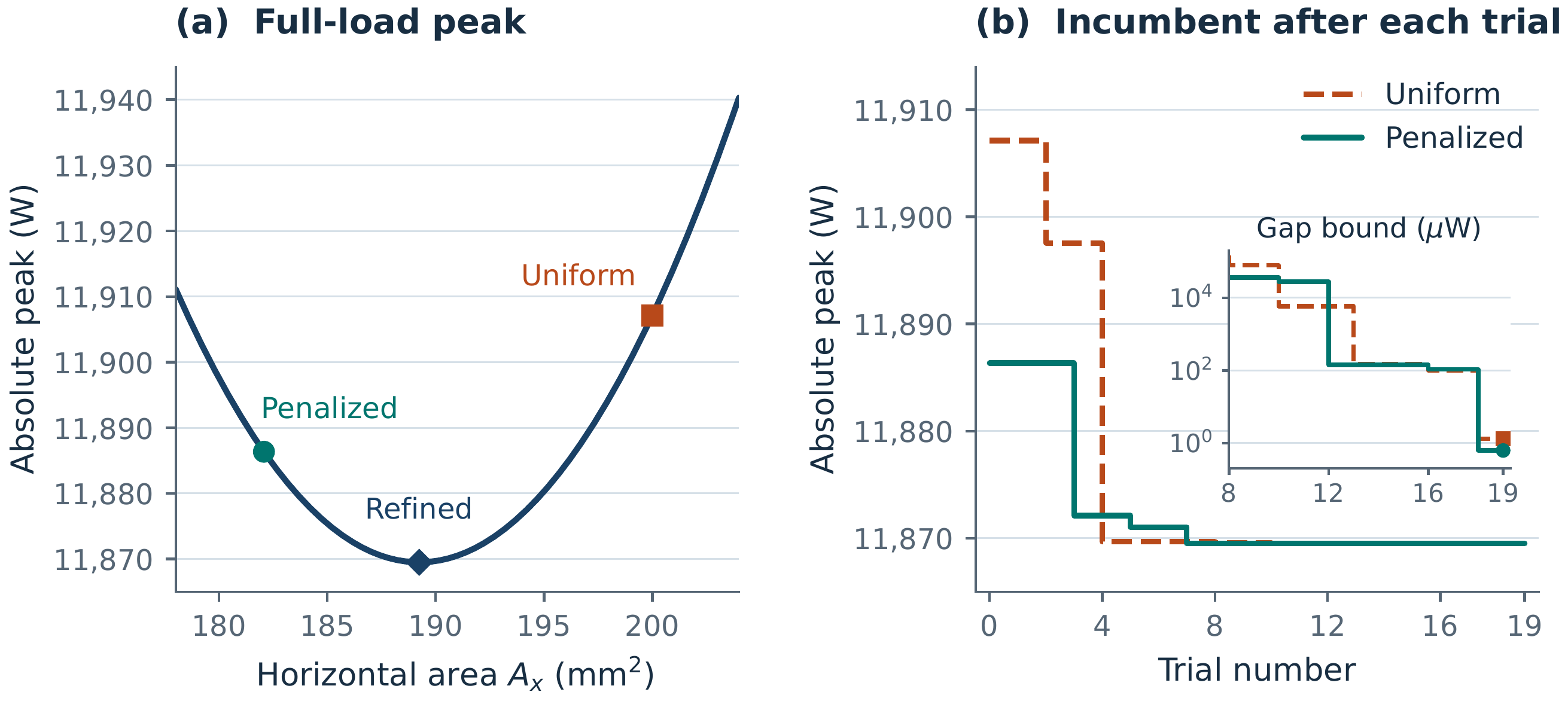}
\caption{Two-tone truss, sign rule. (a) Absolute peak (W) versus
horizontal area (\(\mathrm{mm}^2\)); both refined points coincide at
this scale. (b) Incumbent peak (W) against proposal number from
uniform and penalized starts. Flat stretches include rejections.}\label{fig:starts}
\end{figure}

Each run accepts seven of 19 proposals. The penalized start lowers
the initial peak by 20.77~W relative to uniform sizing but both runs
reach the same displayed peak (Table~\ref{tab:starts} and
Figure~\ref{fig:starts}). No computational advantage follows from
these counts. To assess how much further improvement is possible,
we bound the physical minimum independently of both searches.

\begin{theorem}[Two-tone optimal value]\label{thm:twotone}
For the stated two-bar model, with power in watts,
\[
 \boxed{11869.50795589<v_*<11869.50795590.}
\]
For each of the four distinct final horizontal areas in
Table~\ref{tab:scalar}, namely \(189.23828125\), \(189.24167275\),
\(189.238271\) and \(189.239312\) in \(\mathrm{mm}^2\),
\(0\le C(s)-v_*<2\,\mu\mathrm W\).
\end{theorem}
\begin{proof}
Take \(z_0=0.8731998635223\) and \(s_0=189.2402922346\) as exact
decimals, not as exact optimizers. Put
\(d=10^{-20}\lfloor 10^{20}\sqrt{1-z_0^2}\rfloor\).
Since \(z_0>0\) and \(2z_0^2>1\), all reciprocal coefficients
in~\eqref{eq:cubic} at \(z_0\) are positive. Thus
\(q(s)=10^4 dP(s,z_0)\) is convex, being a positive sum of reciprocals
of positive affine functions. It bounds \(C(s)\) from below by the
one-phase argument. Its tangent at \(s_0\) gives
\[
 v_*\ge\min_{s\in\{80,320\}}\{q(s_0)+q'(s_0)(s-s_0)\}
 >11869.50795589 .
\]
For an upper test at fixed \(s\) and \(b>0\), form
\(R(z)=b^2-10^8(1-z^2)P(s,z)^2\). This rational polynomial is
positive at \(-1\). Its exact real-root count on \([-1,1]\) is zero
for \((s,b)=(s_0,11869.50795590)\), so \(C(s_0)<b\). The count
is also zero for each final area with \(b=11869.50795789\). Subtracting
the lower bound proves the four loss estimates. The endpoint comparisons
and all five root counts are reproduced with rational arithmetic in
\texttt{review\_checks.py}.
\end{proof}

\FloatBarrier
\subsection{A frame with a moving critical phase}\label{sec:portal}
\begin{figure}[htbp]
\centering\includegraphics[width=\linewidth]{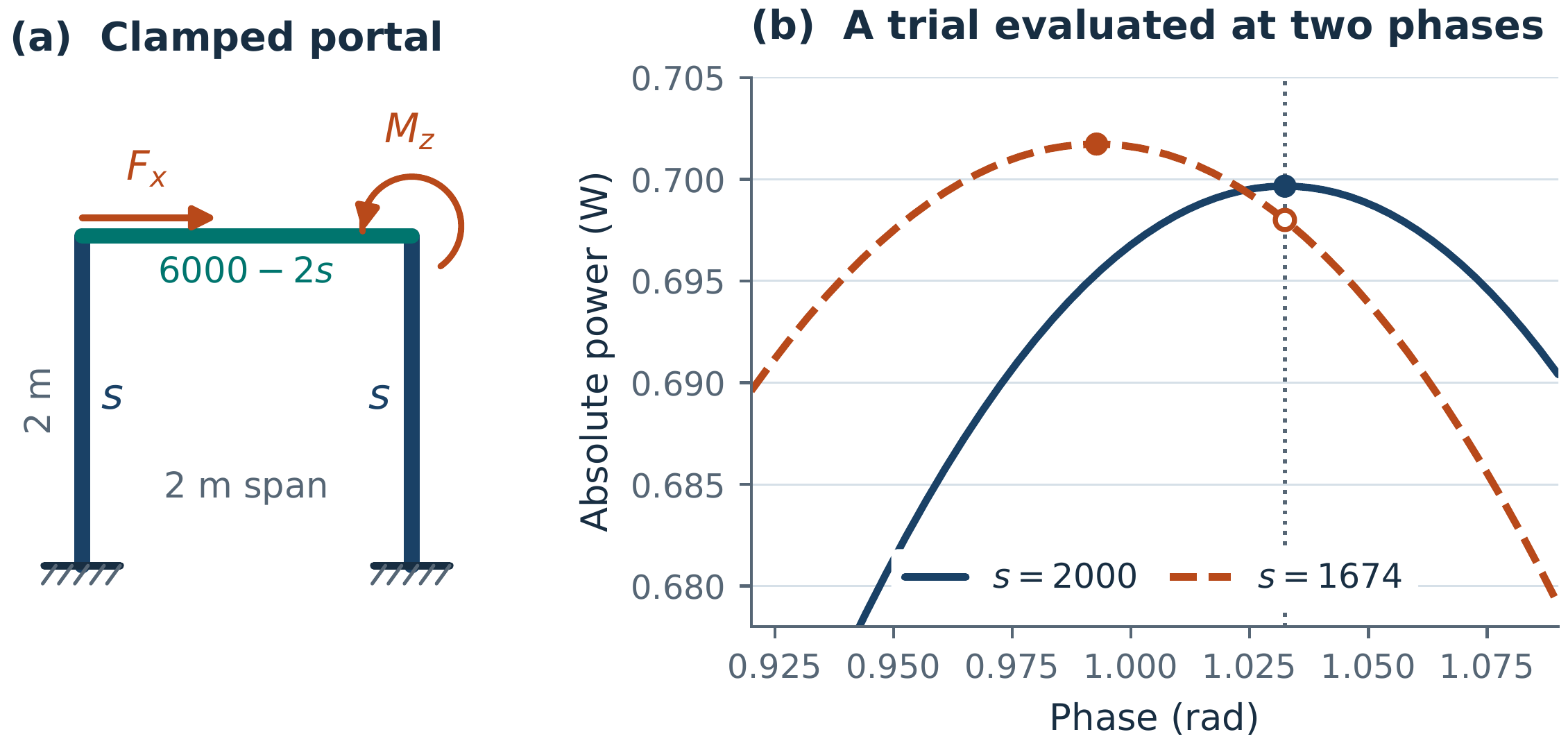}
\caption{Portal frame. (a) Column and beam areas in \(\mathrm{mm}^2\).
(b) Absolute power (W) versus phase (rad). The dotted line marks a
critical phase of uniform sizing (\(s=2000\)). The diagnostic trial at
\(s=1674\) lowers power there (open circle), but its peak shifts to
the left and exceeds the old peak. Filled circles mark the two peaks
in this phase window.}\label{fig:portal}
\end{figure}

The square portal in Figure~\ref{fig:portal}(a) has fixed bases,
rigid roof joints and three 2~m Euler--Bernoulli elements. We use
\(E=210\)~GPa, \(\rho=7850\,\mathrm{kg/m^3}\), square sections
\(I=A^2/12\) and consistent axial and bending mass matrices without
rotary inertia. Each roof joint has two translations (m) and one
rotation (rad). The column areas are both \(s\) and the beam area is
\(6000-2s\), in \(\mathrm{mm}^2\), with \(1000\le s\le2500\).
The total mass is 94.2~kg. The first natural frequency must be at
least 4.25~Hz. No stress or displacement limits are imposed.
At \(\theta=4\pi t\), the left roof joint carries a horizontal force
\(100\cos\theta\)~N and the right carries a moment
\(-50\sin(2\theta)\)~N\,m. Their conjugate velocities are the left
horizontal velocity and right angular velocity, respectively.

\paragraph{A misleading improvement.}
Consider a separate trial from uniform sizing \(s=2000\) to \(1674\).
On a \(2^{20}\)-point grid, one critical phase at the start is near
\(1.03242\)~rad. At this phase the magnitude falls from \(0.699662\)
to \(0.698000\)~W. Yet the trial reaches \(0.701730\)~W near
\(0.99276\)~rad (Figure~\ref{fig:portal}b). Both designs pass the
frequency test. The time interpolation allowances are below
\(3\times10^{-11}\)~W. A comparison at the old phase alone would
therefore reverse the decision. This diagnostic is not counted among
the following proposals.

\paragraph{Sequential refinement.}
Starting at \(s=2000\), we take a step opposite the sign of the
signed sensitivity at a largest sampled magnitude, clipping to the
area interval. Algorithm~\ref{alg:update} starts with \(h=400\),
stops below \(0.1\,\mathrm{mm}^2\) or at 60 trials, and uses
\(T=16{,}384\) with~\eqref{eq:interval}. We add \(10^{-8}\)~W to the
trial upper endpoint and subtract the same amount from the incumbent
lower endpoint. Five of 17 trials pass:
\[
 2000\ \longrightarrow\ 1800\ \longrightarrow\ 1850\
 \longrightarrow\ 1837.5\ \longrightarrow\ 1840.625\
 \longrightarrow\ 1839.84375 .
\]
The final beam area is \(2320.3125\,\mathrm{mm}^2\). The first mode
changes from 8.529 to 7.950~Hz and remains above 6.93~Hz at every
trial. Evaluating both endpoints on the finer grid gives a reduction
from 0.69966242 to 0.68002595~W, or \(2.81\%\).

The largest dynamic condition number in the stated coordinates is
below \(1.55\times10^4\) over these trials. Direct force--velocity
products from a modal solution at 511 shifted phases agree with the
Fourier calculation to within \(4\times10^{-12}\)~W in the reported
run. This is a floating-point cross-check, not a bound on roundoff.
The stopping decision does not establish stationarity or optimality.

\FloatBarrier
\subsection{Comparing proposals at fixed accuracy}\label{sec:scalar}
In each block of Table~\ref{tab:scalar} we hold the starting design,
feasibility checks, initial radius, cutoff, 60-proposal cap and
full-period comparison fixed. Each rule proposes a scalar area change.
We clip to the area interval and count each nonzero trial, including
revisits. The two-tone test uses rational peak intervals; the portal
uses the same guarded grid as in Section~\ref{sec:portal}. We recheck
portal endpoints by modal superposition and direct power products on
a half-step shifted grid of \(2^{20}\) phases.

\begin{table}[htbp]
\centering
\caption{Matched scalar searches. \(U_3\) is the incumbent upper endpoint
after three proposals; counts are accepted/proposed. Area is \(A_x\) or
\(s\) in \(\mathrm{mm}^2\). Peak is the final truss upper endpoint or portal
modal estimate, rounded to nearest. Gap bounds on \(C-v_*\) use the
unrounded truss interval and Theorem~\ref{thm:twotone}, rounded up in
\(\mu\mathrm W\); dashes indicate no bound.}\label{tab:scalar}
\small\setlength{\tabcolsep}{3pt}
\begin{tabular*}{\linewidth}{@{\extracolsep{\fill}}llrrrrr@{}}
\toprule
Model, start & Rule & \(U_3\) (W) & Counts & Area & Peak (W) & Gap \((\mu\mathrm W)\)\\
\midrule
Truss, uniform & Sign & 11\,897.5680 & 7/19 & 189.23828125 & 11\,869.507957 & 1.325 \\
 & Poll & 11\,897.5680 & 7/34 & 189.23828125 & 11\,869.507957 & 1.325 \\
 & Secant & 11\,869.5080 & 2/3 & 189.23827100 & 11\,869.507957 & 1.338 \\
\addlinespace[3pt]
Truss, penalized & Sign & 11\,872.1214 & 7/19 & 189.24167275 & 11\,869.507957 & 0.628 \\
 & Poll & 11\,886.3498 & 7/35 & 189.24167275 & 11\,869.507957 & 0.628 \\
 & Secant & 11\,869.5080 & 2/3 & 189.23931200 & 11\,869.507956 & 0.320 \\
\addlinespace[3pt]
Portal, uniform & Sign & 0.681255 & 5/17 & 1\,839.84375000 & 0.68002595 & -- \\
 & Poll & 0.681255 & 5/31 & 1\,839.84375000 & 0.68002595 & -- \\
 & Secant & 0.680026 & 2/3 & 1\,840.01553800 & 0.68002593 & -- \\
\bottomrule
\end{tabular*}
\end{table}

\paragraph{Proposal rules.}
Sign uses the reference step. Poll tries \(-h\) then \(+h\), stopping
at the first improvement and halving \(h\) only if both fail. It does
not use the computed derivatives. Secant starts with the sign step.
At incumbent \(s\) and last distinct comparison point \(s'\), write
\(\gamma,\gamma'\) for the slopes of the attained magnitude used by the sign rule.
If \(\xi=(\gamma-\gamma')/(s-s')>0\), use \(-\gamma/\xi\), rounded to
\(10^{-6}\,\mathrm{mm}^2\) and clipped to \([-h,h]\); otherwise use the
sign step. After acceptance the previous incumbent becomes the comparison
point; after rejection the rejected trial does. As for sign, rejection
halves \(h\). Both the radius and the proposed secant displacement are
subject to the same lower cutoff. This is a proposal heuristic, not a
smoothness assumption on the maximum.

\paragraph{Accuracy versus proposal counts.}
Sign and poll reach the same design in each block but take different
numbers of proposals. Each secant run stops on a short proposed move
after three trials, not on a small radius. For the truss the separate
root counts in Theorem~\ref{thm:twotone} cover all four distinct
endpoints. For the portal the guarded intervals at the two returned
areas overlap. The last digits of the modal estimates therefore do not
establish a ranking. Counts measure proposals, not time or convergence rates.

\paragraph{Sensitivity to the initial area.}
Rounding the penalized proposal to the nearest multiple of
\(10\,\mathrm{mm}^2\) gives \(s=180\). Starting instead at the admissible
boundary \(s=80\) raises the initial peak from \(11\,897.57\) to
\(18\,207.47\)~W. Both pass the original constraints. With the same sign
rule they require 18 and 22 proposals, respectively, and return
\(189.23828125\,\mathrm{mm}^2\). After three proposals their upper
endpoints are \(11\,869.70\) and \(11\,907.12\)~W. The starting area affects
the early result, but these runs do not establish a general advantage
for the auxiliary initialization.

\FloatBarrier
\subsection{When does the grid resolve a four-bay design?}\label{sec:four}

The truss in Figure~\ref{fig:models} has fixed pins
\(B_i=(0.60i,0)\), \(0\le i\le4\), and free joints
\(U_i=(0.60(i-1)+0.10,0.50)\), \(1\le i\le4\), in metres.
Both legs from \(U_i\) to \(B_{i-1},B_i\) have area
\(a_i\in\{100,120,\ldots,460\}\) in \(\mathrm{mm}^2\), with
\(\sum_i a_i=960\). Three ties of area \(240\,\mathrm{mm}^2\)
join successive free joints. With \(E=70\) GPa and
\(\rho=2700\,\mathrm{kg/m^3}\), each allocation uses 4.320887~kg
of material. Each bar contributes \(EA_e b_e^\top b_e/L_e\) to
stiffness, where \(b_e x\) is its extension. We lump half its mass
at each end and add 1~kg at each free joint. The only loads, in N, are
\[
 f_{U_1,x}=10\,000(1+\cos6\theta),\qquad
 f_{U_4,y}=-24\,000\cos^{128}(\theta/2),\qquad
 \theta=10\pi t \quad (t\text{ in s}).
\]
The lowest first mode among 3,615 allocations is 393.29~Hz, above
the highest forcing frequency of 320~Hz. For \(k=0,\ldots,64\),
we enforce \(D_k\succeq10^6 I\) in N/m. The smallest eigenvalue
observed is \(3.195\times10^6\) N/m; the largest condition number
is 31.98. With \(F_k,X_k\) the force and displacement cosine
amplitudes, harmonics 1 and 2 contribute
\(\omega_0(F_2^\top X_1-2F_1^\top X_2)/2\) to the coefficient of
\(\sin\theta\). Its magnitude exceeds 2.061~W throughout the catalogue.

We first screen absolute axial stress and Euclidean joint displacement
under the full load at 160~MPa and 1.00~mm. At \(T=8192\) the largest
interpolation allowances are below \(0.000431\)~MPa and
\(3.27\times10^{-6}\)~mm. Upper bounds admit 2,604 allocations;
sampled violations exclude all others. We use this same set on
every power grid, with \(10^{-6}\) padding in each quantity's units.

\begin{table}[htbp]
\centering
\caption{Enumeration under the full pulse. The last column subtracts
the selected upper endpoint from the smallest competing sampled peak,
with \(10^{-6}\)~W padding on each side. Positive values indicate
numerical separation on the screened catalogue. Powers are in W.}
\label{tab:four-mesh}
\small\setlength{\tabcolsep}{5pt}
\begin{tabular}{@{}rlrrr@{}}
\toprule
\(T\) & Selected areas (\(\mathrm{mm}^2\)) & \(C_T\) & \(U_T-C_T\) & Separation\\
\midrule
16   & 460, 260, 100, 140 & 634.647 & 6670.125 & \(-6667.150\)\\
64   & 380, 100, 100, 380 & 1252.752 & 206.662 & \(-205.222\)\\
128  & 360, 100, 100, 400 & 1374.736 & 50.710 & \(-50.201\)\\
1024 & 360, 100, 100, 400 & 1374.736 & 0.792 & \(-0.284\)\\
2048 & 360, 100, 100, 400 & 1374.736 & 0.198 & \(0.635\)\\
8192 & 360, 100, 100, 400 & 1374.827 & 0.012 & \(0.754\)\\
\bottomrule
\end{tabular}
\end{table}

The sampled winner stabilizes at 128 points, but only at 2,048
does its interval first separate on the tested dyadic sequence
(Table~\ref{tab:four-mesh}). Refining to 131,072 points gives
\([1374.83112,1374.83118]\)~W for this design. The 16-point choice
instead reaches 2331.98~W. Retaining both force means and only
\(k=6\), the largest oscillatory coefficient by \(\|F_k\|_2\),
also selects that allocation: truncation reduces the vertical crest
from 24.00 to 3.62~kN. A finer grid for this reduced load cannot
restore the missing harmonics.

\begin{figure}[htbp]
 \centering\includegraphics[width=\linewidth]{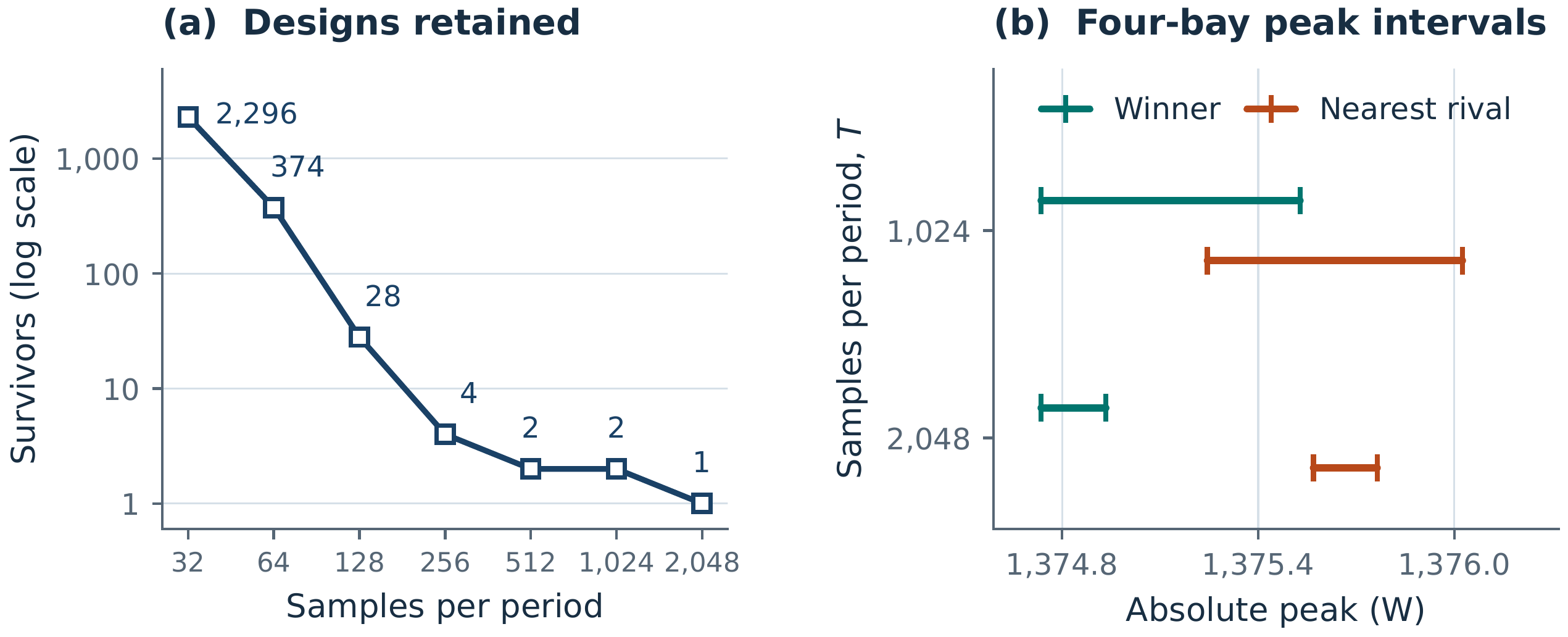}
 \caption{Four-bay pulse, interval elimination. (a) Surviving designs
 (log scale) versus samples per period. (b) Absolute peak intervals
 (W) at 1,024 and 2,048 samples for the two smallest sampled peaks.
 The rival's
 lower endpoint clears the selected upper endpoint at 2,048 samples.}
 \label{fig:pruning}
\end{figure}

Enumeration gives \(L_T=v_T\). In~\eqref{eq:sample-design-gap},
the sampled optimization term vanishes for each row but is
502.4274~W for the uniform \(240\,\mathrm{mm}^2\) allocation at
\(T=8192\), against only 0.0181~W of sampling allowance.
With elimination starting at \(T=32\), successive doublings leave
2,296, 374, 28, 4, 2, 2 and 1 designs (Figure~\ref{fig:pruning}).
Ranking uses 293,504 power samples, including repeats, versus
\(2604\times2048=5{,}332{,}992\) on a common final grid, a reduction
of \(94.50\%\). Only \(1/2604\) (\(0.0384\%\)) survives. With valid
intervals elimination adds no design loss: it removes no minimizer.
The final grid allowance is still \(0.198\)~W. Counts exclude response
solves and screening; the floating-point padding does not certify roundoff.

\paragraph{Grid origin and a separate comparison.}
Changing the origin by half a mesh step at \(T=1024\) leaves the
selected areas unchanged but changes the padded separation from
\(-0.283650\) to \(+0.141554\)~W. The curvature allowance is the same:
the shifted mesh includes the interval across the end of the period.
In a second check we chose one phase, \(\theta=2\pi(3/128)\), after
selection. Direct force--velocity products there give a minimum
magnitude of 1375.244337~W over the other 2,603 feasible designs.
The selected design's 2,048-point upper estimate is 1374.933730~W.
Even with padding on both sides the separation is 0.310604~W.
The rival test needs no phase maximization, but the selected design
still needs a full-period upper bound.

\begin{table}[htbp]
\centering
\caption{Equal-mass designs under the original pulse, evaluated at
131,072 phases. Areas are in \(\mathrm{mm}^2\), stress in MPa,
displacement in mm and positive work in J per cycle. The labels
identify the selection criterion, not a change of evaluation load.}
\label{tab:engineering}
\small\setlength{\tabcolsep}{4pt}
\begin{tabular}{@{}llrrrr@{}}
\toprule
Selection & Areas & Peak (W) & Stress & Displ. & \(W_+\)\\
\midrule
Uniform & 240, 240, 240, 240 & 1877.25 & 72.23 & 0.7921 & 53.52\\
Positive work & 460, 100, 100, 300 & 1455.55 & 57.49 & 0.6006 & 40.79\\
Mean and tone 6 & 460, 260, 100, 140 & 2331.98 & 126.72 & 0.9444 & 44.54\\
Full peak & 360, 100, 100, 400 & 1374.83 & 42.55 & 0.7022 & 45.50\\
\bottomrule
\end{tabular}
\end{table}

\paragraph{Mechanical comparison.}
Relative to uniform sizing, the full-peak selection reduces absolute
peak power by \(26.76\%\), maximum stress by \(41.09\%\), maximum
displacement by \(11.35\%\) and positive work by \(14.98\%\)
(Table~\ref{tab:engineering}). Minimizing positive work instead uses
less energy per cycle but permits a larger peak. These criteria are
therefore not interchangeable. Direct power and energy-balance
checks at 2,001 shifted times give residuals below
\(5\times10^{-12}\)~W for these four designs in the reported run.

\FloatBarrier
\subsection{Changing the measurement at fixed mass}\label{sec:metrics}
We now keep all 2,604 feasible allocations, the full pulse and
enumeration fixed, changing only the quantity minimized. In addition
to \(C\) and \(W_+\) we use rms power \(G\), mean kinetic energy
\(\mathcal T\), the signed mean pairing \(B_f=\langle f^\top x\rangle\)
and the rms norm \(X\) of the eight free translations. The pairing
is an explicitly chosen displacement measure, not net work.
For the cosine amplitudes of this example, orthogonality gives
\[
\begin{aligned}
 G^2&=2\sum_{j=1}^{128}|c_j|^2,&
 \mathcal T&=\tfrac14\sum_{k=1}^{64}(k\omega_0)^2 X_k^\top M X_k,\\
 B_f&=F_0^\top X_0+\tfrac12\sum_{k=1}^{64}F_k^\top X_k,&
 X^2&=\|X_0\|^2+\tfrac12\sum_{k=1}^{64}\|X_k\|^2 .
\end{aligned}
\]
Indeed, unequal frequencies integrate to zero and each squared
nonconstant sine or cosine has mean \(1/2\). A separate sum over
521 shifted phases checks these four quantities at the selected
designs: none of the nonzero orders through 256 is a multiple of 521.
For work we integrate the positive part of the linear interpolant
of signed power, splitting at a zero on each sign-changing segment.
Since the positive part is 1-Lipschitz, the work allowance is
\(P E_T\). These are numerical comparisons with analytic time bounds.

\begin{table}[htbp]
\centering
\caption{Five allocations selected by six criteria under the same pulse.
Areas in \(\mathrm{mm}^2\); \(C,G\) in W, \(W_+,B_f\) in J,
\(\mathcal T\) in mJ and \(X\) in mm. Bold entries identify the
selection criterion.}\label{tab:metrics}
\small\setlength{\tabcolsep}{3.9pt}
\begin{tabular*}{\linewidth}{@{\extracolsep{\fill}}lrrrrrr@{}}
\toprule
Areas & \(C\) & \(W_+\) & \(G\) & \(\mathcal T\) & \(B_f\) & \(X\)\\
\midrule
360, 100, 100, 400 & \textbf{1374.83} &45.502&577.83&3.04481&5.5781&0.54528\\
460, 100, 100, 300 &1455.55&\textbf{40.785}&\textbf{531.65}&2.47887&4.9564&0.47859\\
460, 180, 100, 220 &1722.08&41.387&559.75&\textbf{2.35666}&4.9825&0.46208\\
460, 120, 100, 280 &1505.76&40.795&535.48&2.43296&\textbf{4.9480}&0.47278\\
460, 200, 100, 200 &1826.54&41.836&574.07&2.35672&5.0200&\textbf{0.46132}\\
\bottomrule
\end{tabular*}
\end{table}

The work and rms-power criteria select the same design here.
Compared with it, peak sizing transfers \(100\,\mathrm{mm}^2\)
from the first bay to the fourth, where the short vertical pulse acts.
This saves \(80.71\)~W of rating at a cost of \(4.72\)~J of positive
work per cycle. The minimum-motion choice needs about \(33\%\)
more peak capacity than the minimum-peak choice.

\begin{figure}[htbp]
\centering\includegraphics[width=\linewidth]{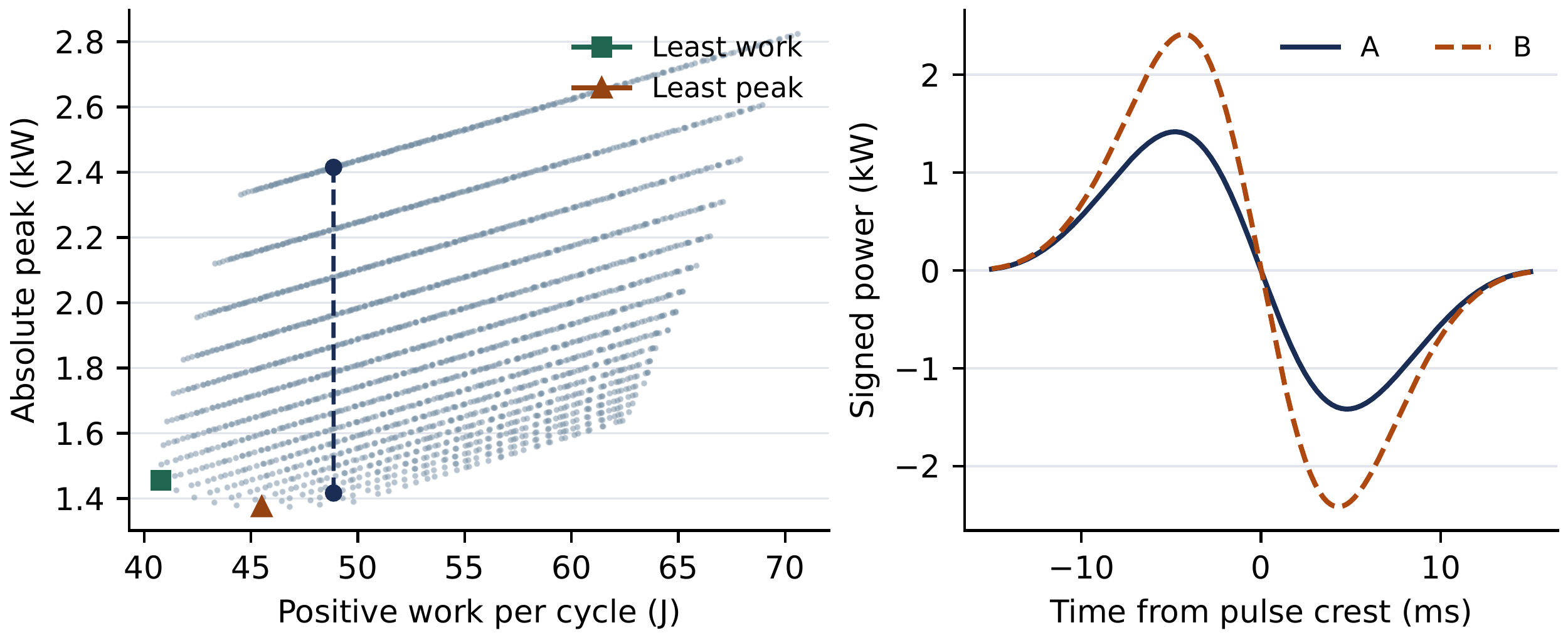}
\caption{Left: all feasible allocations, with the two minima marked
and a matched-work pair joined by a dashed line. Right: signed power
near the pulse crest for the lower-peak (A) and higher-peak (B) designs.
The near equality of cycle work does not constrain the two crests
to be close.}\label{fig:objectives}
\end{figure}

For an illustrative comparison we screened pairs whose 8192-point
positive work estimates differ by less than \(0.002\)~J, choosing
the largest sampled peak ratio among them. On reevaluation at
131,072 phases, A, \((300,140,100,420)\), and B,
\((360,300,160,140)\), give \(48.86731\) and \(48.86603\)~J.
Adding both interpolation allowances gives a difference below
\(0.00131\)~J. Their peaks are \(1416.82\) and \(2414.77\)~W,
respectively, with time allowances below \(0.00011\)~W.
Figure~\ref{fig:objectives} shows why similar work is compatible with
a \(70.4\%\) increase in rating. The pair demonstrates possibility,
not prevalence.

\FloatBarrier
\subsection{A zero peak under a rotating load}\label{sec:zero}
\begin{figure}[htbp]
\centering\includegraphics[width=\linewidth]{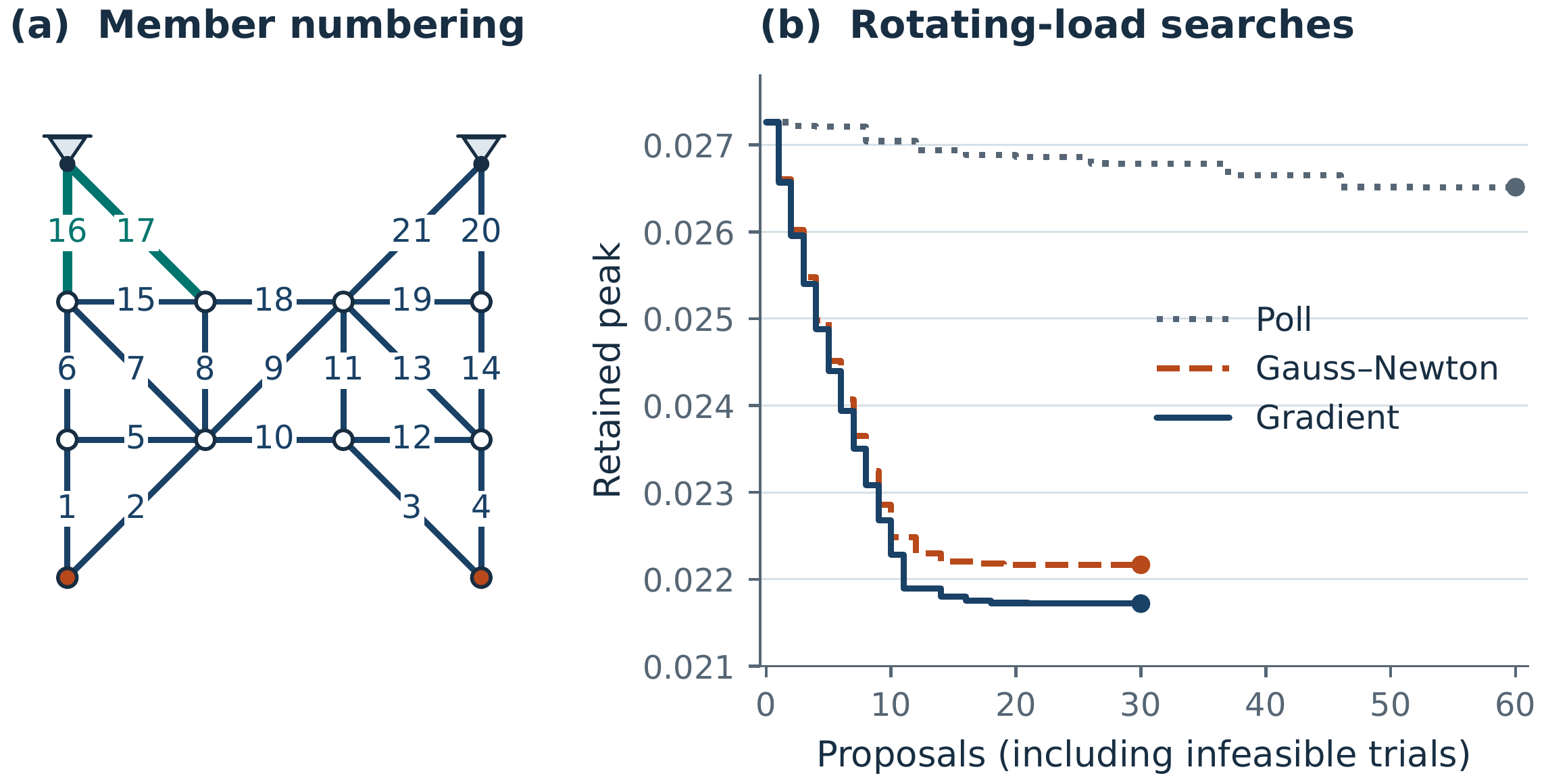}
\caption{Rotating load. (a) Member numbers, fixed pins (triangles)
and loaded joints (filled circles). Members 16 and 17 vary in the
certificate. (b) Full-period peak in normalized units after each
proposal in Section~\ref{sec:rotationsearch}. All 21 areas can change
in the searches. The independently certified zero lies below the
plotted range.}\label{fig:geometry}
\end{figure}

Here the question is whether a nonzero load can give zero instantaneous
power throughout the cycle without a singular response. The truss
in Figure~\ref{fig:geometry}(a) has pins at \((0,3)\) and \((3,3)\).
The free joints, in order, are \((0,0)\), \((3,0)\), then \((j,1)\)
and \((j,2)\) with \(j=0,1,2,3\) along each row. Each contributes
horizontal and vertical translations in that order. Thus the first
four coordinates correspond to the two loaded bottom joints.

In normalized units the bar model has \(E=25\,000\), density one
and consistent translational mass. The script \texttt{geometry.py}
checks every entry of the 21 pairs of reduced \(20\times20\) matrices
against this geometry to six decimal places. The optimization uses
the recorded decimals as exact rationals, not the unrounded model.
Set \(K=\sum_i a_i K_i\), \(M=\sum_i a_i M_i\),
\(D=K-225M\), \(a_i\ge0.001\), and \(q^\top a\le1\), with
\(q_i=\sqrt2\) for \(i\in\{2,3,7,9,13,17,21\}\) and 1 otherwise.
Require \(M\succeq0.03I\) and \(D\succeq2I\). The load is
\(f=e\cos(15t)+b\sin(15t)\), where the first four rows of
\(E_f=[e,b]\) are
\[
 \frac12\begin{bmatrix}0&-1\\1&0\\0&1\\1&0\end{bmatrix},
 \qquad \text{and all other rows are zero.}
\]
Write \(R=E_f^\top D^{-1}E_f\) and
\(F=(R_{12},(R_{22}-R_{11})/2)^\top\). By~\eqref{eq:single},
\(C=15\|F\|_2\). The two components must vanish together: the
load vectors must be orthogonal and have equal length in the inner
product induced by \(D^{-1}\).

\begin{theorem}[Rotating-load certificate]\label{thm:zero}
For these data the global minimum is zero. With 19 areas fixed at
the values below, exactly one such design lies in the stated box for
\((a_{16},a_{17})\).
\end{theorem}
\begin{proof}
Use the following center, read across rows in member order:
\[
\begin{array}{rrrr}
 .0454028&.0470096&.0471181&.0455723\\
 .0449262&.04486&.0460965&.043688\\
 .0428185&.0447028&.0446971&.0448996\\
 .046128&.0445235&.0443893&.00567146696596\\
 .01278961217290&.0441642&.0443234&.0439836\\
 .0438493&&&
\end{array}
\]
Vary only \(x=(a_{16},a_{17})\) in \(\|x-x_0\|_\infty\le r=10^{-12}\)
about the indicated pair. Every area exceeds 0.005. Replacing
\(\sqrt2\) by 1.414214 bounds the mass above by 0.991. At all four
corners rational symmetric elimination gives positive pivots for
\(M-0.03I\) and \(D-2I\). Affinity and convexity extend both strict
inequalities to the box.

Set \(A_i=K_i-225M_i\), \(V_0=D(x_0)^{-1}E_f\), and
\(J_0=F'(x_0)\). Rational inversion verifies that this Jacobian
is nonsingular. The derivative matrices of \(R\) at the center
are \(-V_0^\top A_i V_0\). The exact checks in \texttt{certify\_zero.py}
give
\[
 \|J_0^{-1}\|_\infty<3,\quad \|J_0^{-1}F(x_0)\|_\infty<10^{-14},\quad
 \max_{i=16,17}\|A_i\|_\infty<60\,000 .
\]
The matrix infinity norm is the maximum absolute row sum. By symmetry
it bounds the spectral norm of each \(A_i\). Differentiating the
inverse twice gives two terms, each with three inverse factors and
two derivative factors. Since \(E_f^\top E_f=I/2\) and
\(\|D^{-1}\|_2\le1/2\), every second partial of either component of
\(F\) has magnitude at most \(H_* = (60\,000)^2/8\).

For \(\Phi(x)=x-J_0^{-1}F(x)\), we have \(\Phi'(x_0)=0\). Each entry of
\(F'(x)-F'(x_0)\) is bounded by \(2rH_*\), so
\(\|\Phi'(x)\|_\infty\le 3\cdot4rH_*=27/5\,000\). Thus \(\Phi\) maps the
closed box into itself, since \(10^{-14}+(27/5\,000)r<r\), and is a
contraction. Its unique fixed point is a zero of \(F\). Nonnegativity
of \(C\) proves global optimality of the value, not uniqueness among
all 21-area designs.
\end{proof}

\paragraph{Why the load direction matters.}
The certificate does not apply to a single force direction. Take instead
\(f=\widehat e\cos(15t)\), \(\widehat e=\sqrt2 e\). For \(D\succ0\),
Cauchy--Schwarz and \(\sum_i a_i\le1\) give
\[
 C=\tfrac{15}{2}\widehat e^\top D^{-1}\widehat e
 \ge\frac{15}{2\widehat e^\top D\widehat e}
 \ge\frac{15}{2\max_i\widehat e^\top(K_i-225M_i)\widehat e}
 >0.0006018 .
\]
The largest directional coefficient is exactly \(997\,000\,003/80\,000\).
Thus the rotating-load zero is not a zero for the single-direction
model. Nor is it a replication of a published optimization run.

\subsection{Local searches on the 21-member truss}\label{sec:rotationsearch}
We vary all 21 areas under the
21 lower bounds, one mass budget and two matrix inequalities of
Section~\ref{sec:zero}. The period is \(2\pi/15\). We evaluate its
peak by the amplitude formula, without a phase grid.

\paragraph{Why uniform sizing is not a baseline.}
A common area \(u\) satisfies \(u\le 1/(14+7\sqrt2)<0.041842\).
For the vector
\[
 v=(-7,-5,1,1,4,3,1,1,0,0,0,0,-1,-1,0,0,0,0,0,0)^\top,
\]
exact substitution gives \(v^\top(\sum_i M_i)v>0\) and
\[
 v^\top\!\left(0.041842\sum_i M_i-0.03I\right)v<-0.095 .
\]
Thus every budget-feasible uniform allocation violates the mass-matrix
floor. Instead all searches start at \(a_i=0.048260257\) for \(i\le4\)
and \(a_i=0.040216881\) otherwise. This point passes the original
constraints and has peak \(0.027262144\) to nine decimals. Neither the
start nor the directions use the box in Theorem~\ref{thm:zero}.

\paragraph{Matched proposals.}
Write \(J=\partial F/\partial a\) for the two-row Jacobian and let
\(\Pi=I-qq^\top/(q^\top q)\). The projected gradient rule uses
\(-\Pi J^\top F\), a descent direction for \(\|F\|_2^2\) when nonzero.
The Gauss--Newton rule uses the minimum-norm least-squares solution of
\(J\Pi p=-F\). Polling tries \(-\Pi e_i,+\Pi e_i\) in member order,
where \(e_i\) is a coordinate vector, and restarts after an improvement.
We scale each direction to length \(h\), add it to the incumbent,
normalize to unit mass and round each area down to a multiple of
\(10^{-9}\). We recheck feasibility and evaluate the full peak.
For infeasible trials this value is diagnostic only.
We start at \(h=0.005\), halve after all directions at that radius fail,
and stop below \(10^{-6}\) or at 60 proposals, counting infeasible trials.

\begin{table}[htbp]
\centering
\caption{Rotating load in normalized units. Counts are accepted/proposed;
infeasible proposals are included in the denominator. Peaks at the common
budget of 30 trials and at termination are rounded from exact enclosures.}
\label{tab:rotation}
\small
\begin{tabular}{@{}lrrrr@{}}
\toprule
Rule & Counts & Infeasible & Peak at 30 & Final peak\\
\midrule
Gradient & 17/30 & 13 & 0.021719798 & 0.021719798 \\
Poll & 11/60 & 0 & 0.026784778 & 0.026514022 \\
Gauss--Newton & 17/30 & 13 & 0.022166672 & 0.022166672 \\
\bottomrule
\end{tabular}
\end{table}

\paragraph{Exact replay of the decisions.}
The gradient and Gauss--Newton searches stopped at the radius cutoff;
polling reached the cap (Table~\ref{tab:rotation}). For the recorded
integer coordinates, \texttt{replay\_rotating.py} checks the mass budget
by isolating the \(\sqrt2\) term and squaring nonnegative quantities.
It tests the matrix margins by fraction-free elimination and compares
\(C^2=225F^\top F\) as a rational number at every proposal, including
rejections. The dynamic matrix remains positive definite even where
it fails the stricter floor. All 120 feasibility and acceptance
decisions agree.

\paragraph{What stopped the searches?}
All 13 rejected gradient trials violate \(M\succeq0.03I\); trial 12
also violates \(D\succeq2I\). All 13 rejected Gauss--Newton trials
violate only the latter condition. Every one of these 26 proposals
would have lowered the peak. Projection onto the mass hyperplane
does not enforce either matrix inequality, so each such rejection
halves the radius. Polling, by contrast, stays feasible but exhausts
its proposal budget (Figure~\ref{fig:geometry}b).

The mass normalization itself does not exclude a zero. If \(a^*\)
is the design in Theorem~\ref{thm:zero}, set
\(\lambda=1/(q^\top a^*)>1\). Then \(F(\lambda a^*)=F(a^*)/\lambda=0\).
Scaling increases the areas and both matrix margins, so a zero also
exists at unit mass. This argument is for continuous areas; rounding
to the search lattice need not preserve an exact zero.

\FloatBarrier
\subsection{Constrained search, cancellation and modal response}\label{sec:sqp}
Can a search approach zero without using the certified box?
From the same two-level start as in Section~\ref{sec:rotationsearch},
we used sequential least squares programming (SLSQP) on the continuous
areas, with \(x=a/0.04\), objective \(\|\gamma F(a)\|_2^2/2\) and
constraints
\[
  a_i\ge0.001,\qquad 1-q^\top a\ge0,\qquad
  \lambda_{\min}(M)/0.03-1\ge0,\qquad \lambda_{\min}(D)/2-1\ge0 .
\]
All positive scales \(\gamma\) preserve the minimizers, but change
the numerical steps and the meaning of an absolute stopping tolerance.
The objective gradient in \(x\) is \(0.04\gamma^2J^\top F\).
For a unit eigenvector \(v\) of a simple least eigenvalue,
differentiation of the eigenvalue equation and left multiplication
by \(v^\top\) give \(\partial_{a_i}\lambda_{\min}(D)=v^\top D_i v\),
where \(D_i=K_i-225M_i\). For the mass matrix the two translational
blocks are identical: \(M=B\otimes I_2\). The same formula applies
to the smaller block \(B\); when its least eigenvalue is simple,
every unit vector in the doubled eigenspace gives the same derivative.
The smallest observed gaps between the first two eigenvalues at
derivative evaluations exceeded \(5.4\,10^{-5}\) for \(B\) and
\(21\) for \(D\).

We tested five scales with SciPy 1.15.2, \texttt{ftol}\(=10^{-14}\)
and a limit of 400 iterations. SLSQP can probe infeasible points;
we checked the final areas, stored to 17 significant digits, as
exact decimals by the rational tests of Section~\ref{sec:rotationsearch}.
All five endpoints passed. The calls in Table~\ref{tab:sqp} count
objective evaluations, not the feasibility-screened proposals in
Table~\ref{tab:rotation}. No timing ranking follows.

\begin{table}[htbp]
\centering
\caption{Rotating load, common start. The final column tests a separate
design obtained by rounding every area down to a multiple of \(10^{-9}\).
The two failures violate \(D\succeq2I\).}
\label{tab:sqp}
\small
\begin{tabular}{@{}rrrrr@{}}
\toprule
\(\gamma\)&Iterations&Calls&Peak, stored design&Peak, rounded down\\
\midrule
15   &61&78&\(1.7452\,10^{-7}\)&\(1.6589\,10^{-7}\)\\
75   &54&99&\(2.9099\,10^{-9}\)&\(6.8434\,10^{-9}\)\\
150  &42&53&\(3.3715\,10^{-14}\)&infeasible\\
750  &31&45&\(9.1523\,10^{-11}\)&infeasible\\
1500 &40&68&\(4.2438\,10^{-15}\)&\(9.4257\,10^{-9}\)\\
\bottomrule
\end{tabular}
\end{table}

At the best of the five stored designs, rational evaluation of
\(C^2\) gives \(4.24379\,10^{-15}\le C<4.24380\,10^{-15}\).
The mass is \(0.999999987\), the smallest area is \(0.00738729\),
and the least eigenvalues of \(M,D\) are \(0.0312895,2.0000547\),
respectively. This is a strictly positive peak. The existence of
an exact zero comes from Theorem~\ref{thm:zero}, independently of
the search. Double precision alone cannot resolve this cancellation:
on 257 shifted phases, direct modal products and the two-coefficient
waveform differed by up to \(1.1\,10^{-14}\) at this design.

For \(K\phi_j=\omega_j^2 M\phi_j\), \(\phi_i^\top M\phi_j=\delta_{ij}\),
the generalized load amplitude is \(p_j=\|E_f^\top\phi_j\|_2\).
Projecting the harmonic response onto mode \(j\) gives coordinate
amplitude \(p_j/|\omega_j^2-225|\). From the start to the best stored
design, \(\omega_1\) fell from \(19.5853\) to \(15.7660\) at forcing
frequency \(15\), while \(p_1\) rose from \(0.1963\) to \(0.3330\).
The first modal amplitude rose from \(0.001238\) to \(0.014129\)
and \(\kappa_2(D)\) from \(379\) to \(3136\).
Cancellation of total input power thus coexists here with a smaller
frequency margin and stronger modal motion. A design specification
that limits vibration must control that response separately.

\FloatBarrier
\subsection{Reproducing the calculations}\label{sec:reproduction}
The archived baseline study ran \texttt{run\_all.py} three times in clean directories, starting
with only the programs, matrix files and their checksums. The searches
are deterministic; there is no random seed. All three runs produced
identical trial histories, table rows and numerical summaries after
excluding elapsed time. Table~\ref{tab:wall} records the cost of
reproducing the baseline results, including interpreter startup and file access.
The ranges measure timing variation, not statistical uncertainty in
the designs. The complete run includes figure generation and the audit. The scripts, input matrices, trial logs and saved outputs are supplied in the ancillary files.

\begin{table}[htbp]
\centering
\caption{Wall time in seconds over three runs on Linux x86-64 with
Python 3.11.16 and one thread requested per numerical library. Rows
report selected stages, not additive components of the median total.
The scalar comparison includes both sensitivity runs.}\label{tab:wall}
\small\setlength{\tabcolsep}{7pt}
\begin{tabular}{@{}lrr@{}}
\toprule
Calculation & Median & Minimum--maximum\\
\midrule
Two-tone starts and reference searches & 2.05 & 2.03--2.62\\
Portal reference search and checks & 0.92 & 0.92--1.16\\
Matched scalar comparisons and sensitivity & 3.93 & 3.84--4.45\\
Four-bay enumeration and screening & 45.85 & 42.55--47.71\\
Four-bay interval elimination & 1.10 & 1.01--1.34\\
Rotating-load zero certificate and geometry & 1.84 & 1.72--2.25\\
Three rotating-load searches & 1.50 & 1.38--1.65\\
Exact replay of rotating-load trials & 11.72 & 11.11--12.04\\
\midrule
Complete run & 82.88 & 80.62--83.92\\
\bottomrule
\end{tabular}
\end{table}

A fresh Windows run (Python 3.13, NumPy 2.2.3, SciPy 1.15.2,
SymPy 1.13.3, Matplotlib 3.10.1) reproduced the three generated
tables and all 3,615 screening decisions, including the 2,604 feasible
allocations. The 120 rotating-load decisions and the certificate
also agreed. Table~\ref{tab:wall} excludes the additional objective
comparison and the constrained searches. The version 4 driver
\texttt{run\_v4.py} repeats the baseline, generates the comparison
and verifies stored endpoints. A separate \texttt{--search} option
in \texttt{independent.py} reruns the five numerical searches.
Last digits and even search paths can depend on the numerical
libraries; the saved decimal designs allow independent rechecking.

\FloatBarrier

\section{Discussion and conclusions}\label{sec:conclusion}
For a common-phase sinusoid, a force--displacement amplitude, mean
absolute power and a bidirectional peak rating select the same
areas at fixed frequency. The four-bay pulse breaks that equivalence.
Minimizing work and minimizing peak capacity allocate material to
different bays, even with a common feasibility screen. Minimizing
kinetic energy or a displacement norm gives further choices.
The appropriate criterion depends on what the installation limits.

A structural design is fixed throughout the cycle. Even local
optimality in the areas therefore requires comparison of global
temporal peaks. A local phase response suffices under the symmetry
or isolation conditions in Section~\ref{sec:optimality}, but not
at general competing crests. The portal example shows the practical
cost of following only the old critical instant. An upper endpoint
below the incumbent lower endpoint warrants acceptance. A global
design claim requires an additional argument over competing designs:
the two-tone example supplies a tangent bound and exact root counts,
while catalogue elimination uses bounds for every remaining rival.

The single-frequency identity, the exact epigraph of a trigonometric
polynomial and a convex design formulation solve different problems.
The first two do not require a relaxation of the design equations.
On a common nonsingular domain the physical truss formulation agrees
with that of Ma et al.; singular state selection and changes in
frequency constraints fall outside that equivalence. Direct harmonic
solves allow nonlinear section laws but do not generally confer
convexity, a global lower bound or an advantage in computation time.

In the rotating-load model a simple feasible start led to markedly
different outcomes under different searches. The smallest recorded
peak is strictly positive; an independent proof establishes zero
elsewhere. At the near-zero design the first participating mode was closer
to excitation and its motion was larger. Frequency,
response and connectivity requirements must be specified explicitly.

\paragraph{Limits of the model.}
The analysis assumes a finite set of harmonics with a common period
and the forced response of an undamped linear system, without free
motion. A frame stiffness that varies quadratically with area still
gives linear equations of motion at each fixed design. Contact or
hysteresis would require a new response model and error analysis.
For broadband loading, impacts or startup transients, a peak over
one nominal period need not bound the peak over the operating history.
Viscous damping generally changes the mean input power and can rule
out exact cancellation. Stress, displacement and other operating limits
must be checked under the full load; a port rating alone predicts
neither fatigue life nor electrical losses.

\section*{Data and code availability}
The accompanying replication archive contains the matrix data,
model definitions, trial histories, catalogue, figure scripts and
rational verification programs. The file \texttt{data.sha256} lists
the hashes of all 42 matrix files. The README maps the experiments
to their outputs and identifies the floating-point checks.

\appendix
\section{An optional initialization for the two-tone truss}\label{sec:lift}
The search in Section~\ref{sec:warm} needs no matrix lift. To test a
second starting point, we use a special case of the penalized
relaxation of Ma et al.~\cite[Appendix~C]{ma2025}. This appendix
specifies the lift, its scaling and how we checked the proposed areas.
For a positive definite block matrix of dynamic stiffnesses
\(\mathsf D\) and a prescribed matrix \(F\), let
\(G=F^*\mathsf D^{-1}F\). The Schur complement gives
\begin{equation}\label{eq:lift}
 \begin{bmatrix}X&F^*\\F&\mathsf D\end{bmatrix}\succeq0
 \quad\Longleftrightarrow\quad X\succeq G.
\end{equation}
The right side does not force equality. Coefficients calculated with
\(X\) need not describe the response of the proposed structure.

Use the dimensionless variables of~\eqref{eq:seedforce}. Let
\(\varphi_{\pm k}\) be half the corresponding force column after removing
the scale; other \(\varphi_j\) vanish. Define
\(S_l=(\varphi_{1+l}^\top,\varphi_{2+l}^\top)^\top\) and
\(d_f=(\ii \varphi_1^\top,2\ii \varphi_2^\top)^\top\). Set
\[
 \mathsf D=\operatorname{diag}(\mathsf D_1,\mathsf D_2),\qquad
 F=[S_1,d_f,S_{-1},S_{-2},S_{-3},S_{-4}].
\]
For \(X=X^*\in\mathbb C^{6\times6}\), using one-based indices, put
\(q_j(X)=X_{2+j,2}+\mathbf 1_{j=1}X_{2,1}\) for \(1\le j\le4\)
and \(g_X=2\operatorname{Re}\sum_{j=1}^4q_j(X)e^{\ii j\theta}\).
The positive velocity indices in~\eqref{eq:series} give \(G_{2+j,2}\);
the only surviving negative index gives \(G_{2,1}\) at \(j=1\).
Hence \(g_G\) is the physical power divided by \(10^4\)~W. We use
\begin{equation}\label{eq:seed}
 \min_{s,b,X}\ b+3\operatorname{tr}X\qquad
 \text{subject to }80\le s\le320,\quad X\succeq G(s),\quad
 b\ge\max_\theta |g_X(\theta)|.
\end{equation}
The last constraint has the Fourier representation~\eqref{eq:fouriergram}.

For \(R=X-G\succeq0\), the two-by-two principal minors and
Cauchy--Schwarz give
\[
 \|g_X-g_G\|_\infty\le2\sum_{i\ne2}|R_{i2}|
 \le2\sqrt{5R_{22}(\operatorname{tr}R-R_{22})}
 \le\sqrt5\operatorname{tr}R .
\]
Since \(3>\sqrt5\), every nonzero slack increases the best penalized
value at fixed \(s\). It therefore suffices to minimize
\(J(s)=C(s)/10^4+3\operatorname{tr}G(s)\), with \(C\) in watts.
This elimination is specific to the chosen scaling, penalty and lift.
The trace term still changes the design objective.

A bounded scalar search followed by rounding to \(10^{-6}\,\mathrm{mm}^2\)
gives \(s=182.073704\). For an accuracy check, fix the sign and phase
at the midpoint of the winning root interval at this design. The signed
value of \(g_G\) there plus \(3\operatorname{tr}G\) is a convex lower
function for \(J\): by the same slack argument it is the minimum of a
linear objective over~\eqref{eq:lift} at each \(s\), with a jointly
convex feasible graph. Its tangent is a global lower bound. Bounding
the tangent at both endpoints and the feasible objective at the seed
by the rational arithmetic of Section~\ref{sec:warm} gives
\[
 5.53042861 < \min_{80\le s\le320}J(s) < 5.53042874 .
\]
The rounded areas passed the original constraints without repair.
This bracket concerns only the penalized problem. The independent
physical bound in Section~\ref{sec:warm} uses neither \(X\) nor the
penalty.

\section{Two full-period tests at a fixed design}\label{sec:poly}

One can also check an upper endpoint \(b\) by testing
\(b-\tau g(\theta,a)\ge0\) over the entire circle for \(\tau=\pm1\).
We give both representations to specify the checks in
Appendix~\ref{sec:grams}. We suppress \(a\), write \(c=(c_j)\), and take
an upper degree bound \(d\ge1\), padding with zeros if needed.

\subsection{Fourier and real interval representations}\label{sec:gramforms}
With \(z=(1,e^{\ii\theta},\ldots,e^{\ii d\theta})^\top\), the Fourier
Gram test of Ma et al.~\cite{ma2025} seeks two Hermitian matrices
\(Q_\tau\succeq0\) of size \(d+1\) satisfying
\begin{equation}\label{eq:fouriergram}
 \sum_{r=0}^{d-j}(Q_\tau)_{r,r+j}
   =b\,\mathbf{1}_{j=0}-\tau c_j,\qquad 0\le j\le d .
\end{equation}
These sums are the coefficients of \(z^*Q_\tau z\).
Sufficiency follows from positive semidefiniteness; necessity follows
from the Fej\'er--Riesz factorization of a nonnegative trigonometric
polynomial.

For a real representation take \(\sigma=\pm1\) and put
\begin{equation}\label{eq:charts}
 (\sin\theta,\cos\theta)=
 \frac{\sigma}{1+u^2}(2u,1-u^2),\quad |u|\le1,\qquad
 w(u)=(1+u^2)^d .
\end{equation}
Given a phase, choose \(\sigma\cos\theta\ge0\) and
\(u=\sigma\sin\theta/(1+\sigma\cos\theta)\). Thus no semicircle is
lost. On either chart \(L_\sigma(u,c)=w(u)g(\theta,a)\) is a real
polynomial of degree at most \(2d\), since
\(e^{\ii\theta}=\sigma(1+\ii u)^2/(1+u^2)\).
Let \(m_j(u)=(1,u,\ldots,u^j)^\top\).

\begin{lemma}[Interval form of the peak test]\label{lem:interval}
A number \(b\) bounds the absolute peak if and only if for each
of the four sign pairs \((\sigma,\tau)\) there are real positive
semidefinite matrices \(H_{\sigma\tau}\), \(J_{\sigma\tau}\)
of sizes \(d+1\), \(d\) such that, identically in \(u\),
\begin{equation}\label{eq:gram}
 bw-\tau L_\sigma
 =m_d^\top H_{\sigma\tau}m_d+
   (1-u^2)m_{d-1}^\top J_{\sigma\tau}m_{d-1}.
\end{equation}
\end{lemma}
\begin{proof}
As \(w\ge1\), the desired bound is equivalent to nonnegativity of
the four left sides on \([-1,1]\). We recall the argument for the
classical Markov--Luk\'acs representation~\cite{laurent2009},
calling the right side of~\eqref{eq:gram} a certificate of order \(d\).
The zero polynomial is immediate. Factor a nonzero polynomial over
the reals. Interior roots have even multiplicity, so they give square
factors. Irreducible quadratic factors, taken with positive leading
coefficients, are sums of squares by completing the square. Orient the
remaining linear factors to be nonnegative on the interval, leaving
a positive constant multiplier. Each such factor has the form
\(a(1+u)+b(1-u)\), with \(a,b\geq0\). Pair them, using the constant
\(1\) for the last partner if needed. A pair has the form
\[
 aa'(1+u)^2+bb'(1-u)^2+(ab'+a'b)(1-u^2),
\]
which lies in the order-one cone, as do the quadratic squares
and positive quadratics. Products of certificates of orders \(j\)
and \(k\) have order at most \(j+k\): products of sums of squares are
sums of squares, and \((1-u^2)^2\) is itself a square. There are at
most \(d\) quadratic factors or pairs, proving the assertion.

\end{proof}

The chart degree is at most \(2d\le4N\); order \(2N\) suffices without an asymptotic relaxation.
The real formulation avoids complex matrix variables at the cost
of four pairs of blocks and coefficient conversion. In particular
\(w\) ranges from \(1\) to \(2^d\); using a power basis for a
high-degree pulse can be poorly scaled. Both tests are affine in
\((b,c)\), not generally in the areas. We use the low-degree
comparison as an independent numerical check, without assigning a
conditioning advantage to the change of variables.

\subsection{Approximating a family of waveforms}\label{sec:surrogate}
Collect the real and imaginary parts of \(c_1,\ldots,c_d\) in
\(y\in\R^{2d}\). There are at most \(4N\) real coordinates, since
the mean vanishes. Let \(h(y)\) denote the absolute peak and let
\(\coefbox\) be a compact box containing the attainable coefficients.
The triangle inequality gives
\(\lvert h(y)-h(y')\rvert\le2\sum_{j=1}^d |c_j-c'_j|\).

If \(p\) approximates \(h\) on the attainable set with
\(-\epsilon_-\le p-h\le\epsilon_+\) and a design minimizes
\(p(y(a))\) to within a known global gap \(\rho\), its loss in
\(C\) is at most \(\epsilon_-+\epsilon_++\rho\). Indeed, compare the
two objectives at that design and at a true minimizer, using one
inequality at each. This gives \(2\epsilon+\rho\) for a symmetric
error and \(\epsilon+\rho\) for a uniform upper envelope.

\paragraph{An explicit polynomial error bound.}
For a constructive alternative, let \(w_i\) be the side lengths of
\(\coefbox\) and rescale the nonconstant coordinates to \(x_i\in[0,1]\).
Independently draw \(Z_i\sim\operatorname{Binomial}(r,x_i)\), and let
\(Y_i\) be the corresponding coordinate after mapping \(Z_i/r\) back
to the box. The tensor Bernstein polynomial \(p_r(y)=\mathbb E h(Y)\)
has degree at most \(r\) in each coordinate. In fact \(p_r\ge h\):
each signed phase value is linear in the coefficients, and taking
the maximum after expectation cannot exceed the expectation of
the maximum. Since \(\mathbb E Y=y\), the one-sided design estimate
applies. By the preceding Lipschitz
bound and \(\operatorname{Var}(Y_i)\le w_i^2/(4r)\),
\[
 \|p_r-h\|_{\infty,\coefbox}\le 2\sum_i\sup_{y\in \coefbox}\mathbb E|Y_i-y_i|
 \le r^{-1/2}\sum_i w_i .
\]
This uniform estimate requires exact values of \(h\) on a tensor grid and can be
expensive in high dimension. It is not a rate for the hierarchy below.

For comparison, the joint and marginal approach of
Lasserre~\cite{lasserre2010} minimizes \(\int_{\coefbox} p\,\mathrm d\varphi\)
for uniform probability \(\varphi\) on the box, imposing nonnegativity
of \(p(y)w-\tau L_\sigma(u,y)\) on \([-1,1]\times\coefbox\). Eliminate
constant coordinates, use the box inequalities and \(1-u^2\), and
add a redundant ball constraint. At order \(r\) require a sum of
squares plus sums of squares times these generators, each term of
degree at most \(2r\), separately for each sign pair.

\begin{remark}[Integral versus uniform accuracy]
Near-minimizers with integral gaps tending to zero give upper
envelopes converging in \(L^1(\varphi)\). To see this, approximate
the continuous \(h\) uniformly by a polynomial with error strictly
below \(\epsilon/2\) and raise it by \(\epsilon/2\). All four
constraints are then strictly positive and admit finite-order
representations by Putinar's theorem~\cite{putinar1993}.
The optimal integrals decrease to \(\int_{\coefbox} h\,\mathrm d\varphi\);
the integral difference equals the \(L^1\) error. The running minima
decrease to \(h\) almost everywhere and hence converge almost
uniformly by Egorov's theorem. A finite catalogue, however, can lie
entirely in a set of zero box measure. This argument alone gives no
uniform tolerance there. No design or error bound in the experiments
uses a polynomial surrogate.
\end{remark}

\subsection{Do the two peak tests agree for independent phases?}\label{sec:grams}
This experiment checks peak evaluation alone. We fix two allocations
from Section~\ref{sec:four}: the uniform design \((240,240,240,240)\)
and the pulse selection \((360,100,100,400)\), in \(\mathrm{mm}^2\).
Neither is updated or used to initialize an optimization here.
For \(\theta=2\pi(40\,\mathrm{Hz})t\), the only forces, in newtons, are
\begin{align*}
 f_{U_1,x}&=4000\cos\theta+3000\cos(2\theta+\pi/3),\\
 f_{U_4,y}&=-5000\cos(\theta-\pi/4)-2000\cos(2\theta+\pi/6).
\end{align*}
Both designs pass the original limits: amplitude sums bound stress
by 21.30~MPa and motion by 0.275~mm. The dynamic matrices have
\(\sigma_{\min}>10.71\)~MN/m and \(\kappa_2<9.70\).
Only mixed products generate odd power harmonics here:
\((2|c_1|,2|c_3|)\) equals \((88.46,212.34)\) and \((69.97,173.65)\)~W,
respectively.

Starting at the largest sampled magnitude on an 8192-point grid,
we take two Newton steps on \(\partial_\theta g=0\). The attained
magnitude \(\ell\) is a lower bound even if another extremum is larger.
We test \(b=\ell+10^{-6}\)~W by spectral factorization of the two
Fourier targets in~\eqref{eq:fouriergram} and, separately, the four
chart targets in~\eqref{eq:gram} after substituting \(u=\cos\phi\).
For each identity, the coefficient residual \(e\) and Gram blocks \(Q\)
give an allowance
\[
 r=\|e\|_1+\sum_Q\dim(Q)\max\{0,-\lambda_{\min}(Q)\}.
\]
Indeed, each basis entry has magnitude at most one, and the chart
denominator is at least one. We add the largest \(r\) in each test
to \(b\), requiring \(\max r<10^{-7}\)~W. Both tests give the same
displayed intervals in Table~\ref{tab:grams}. These double-precision
checks concern the degree-four waveforms, not the degree-128 pulse.
They do not enclose rounding errors in the response, coefficients or
eigenvalues. Residuals can vary with the numerical libraries.

\begin{table}[htbp]
\centering
\caption{Absolute peak intervals (W), rounded outwards for display.
The grid uses~\eqref{eq:interval}; both Gram tests use
\([\ell,b+\max r]\). The last two columns report \(\max r\) in W.}
\label{tab:grams}
\small\setlength{\tabcolsep}{4pt}
\begin{tabular}{@{}lccrr@{}}
\toprule
Design & Grid & Both Gram tests & Fourier & Charts\\
\midrule
Uniform & [352.774568, 352.774866] & [352.7748144, 352.7748155] &
\(3.75\times10^{-9}\) & \(1.50\times10^{-10}\)\\
Pulse & [299.734545, 299.734790] & [299.7345922, 299.7345933] &
\(3.34\times10^{-9}\) & \(1.60\times10^{-10}\)\\
\bottomrule
\end{tabular}
\end{table}

\FloatBarrier
\clearpage
\section{Verification checklist for a new problem}\label{sec:checklist}

\noindent Use one sheet per load case. Record the structure, units and
allowable peak error before comparing areas. Repeat the response and
feasibility checks whenever the areas change.

\begin{enumerate}[label={\textcolor{peakgreen}{\(\square\)\enspace\textbf{\arabic*.}}},
  leftmargin=3.1em,labelsep=.7em,itemsep=9pt,topsep=10pt,parsep=0pt]
\item \textbf{Define the rating.}
Identify the forces and conjugate velocities at the drive. For a shared
bidirectional port, sum the signed contributions before taking the
magnitude: \(C(a)=\max_\theta|f^\top\dot x|\). Give separate drives
their own limits if they cannot exchange power.

\item \textbf{Specify the full load.}
Write the static term and the sine and cosine vectors at each order
\(k\) of the fundamental frequency \(1/P\). Check that the forced
periodic response describes the operating case. Record any omitted
harmonics and bound their effect separately.

\item \textbf{Check the structure and its frequency margins.}
Apply supports, area limits and the mass budget. Check the mass and
stiffness floors in~\eqref{eq:feasible} and verify
\(\sigma_{\min}(K-(k\omega_0)^2M)\ge\eta_k>0\) at each retained order.
Enforce any required below-resonance condition separately.

\item \textbf{Solve and screen each candidate.}
Solve the static and harmonic equations with the full load. Check
stress and displacement limits throughout the cycle. Refine uncertain
checks before declaring a design feasible or excluding it. Save the
residuals for the error bound in Theorem~\ref{thm:transfer}.

\item \textbf{Size the phase grid.}
Form the signed power coefficients in~\eqref{eq:series}. Choose
\(B\ge\curv(a)=2\sum_{j=1}^d j^2|c_j(a)|\). For a sampling allowance
\(\varepsilon>0\), take a positive integer
\(T\ge\pi\sqrt{B/(2\varepsilon)}\) and set \(\Delta=2\pi/T\).
Use a common bound over all designs if one grid must meet the tolerance
everywhere.

\item \textbf{Enclose the peak.}
Take \(C_T\) as the largest magnitude at the \(T\) distinct phases.
With exact data, \(C_T\le C\le C_T+B\Delta^2/8\). Enlarge the interval
for errors in the solves and arithmetic. Record both endpoints
\([L,U]\) and the phase giving the largest sample.

\item \textbf{Compare feasible designs.}
Accept a trial \(b\) over \(a\) if \(U(b)<L(a)\). Refine overlapping
intervals or report an unresolved comparison. In a catalogue, discard
a feasible rival only if its lower endpoint exceeds a feasible upper
endpoint (Algorithms~\ref{alg:update} and~\ref{alg:prune}).

\item \textbf{State what the search proved.}
For a global claim, obtain \(L_T\le\min_{a\in\A}C_T(a)\) on the same
mesh. Then \(C(b)-v_*\le U(b)-L_T\) for a feasible \(b\)
(Theorem~\ref{thm:overview}). Without a global bound, report the
achieved rating, the comparisons made and the stopping rule.
\end{enumerate}

\decisionnote{Record with the result.}{Save the load, areas, constraint
margins, grid and peak interval. Distinguish a numerical estimate from
a verified enclosure that accounts for roundoff.}

\vspace{1.35em}
\noindent{\color{peakgreen}\sffamily\bfseries Verification record}\par
\smallskip
\noindent\begin{tabularx}{\linewidth}{@{}lXlX@{}}
\toprule
\small Load case & & \small Design ID & \\[9pt]\midrule
\small Grid size \(T\) & & \small Allowance \(E_T\) & \\[9pt]\midrule
\small Peak interval \([L,U]\) & & \small Units & \\[9pt]\midrule
\small Decision & \multicolumn{3}{l}{\(\square\) Accept \qquad \(\square\) Retain incumbent \qquad \(\square\) Unresolved}\\[5pt]
\bottomrule
\end{tabularx}


\clearpage

\begin{thebibliography}{99}
\small
\setlength{\itemsep}{.4em}
\setlength{\parskip}{0pt}
\bibitem{silva2019}
O.~M. Silva, M.~M. Neves and A.~Lenzi.
A critical analysis of using the dynamic compliance as objective function
in topology optimization of one-material structures considering steady-state
forced vibration problems. \emph{Journal of Sound and Vibration}
\textbf{444} (2019), 1--20.
\href{https://doi.org/10.1016/j.jsv.2018.12.030}{doi:10.1016/j.jsv.2018.12.030}.

\bibitem{tyburec2026}
M.~Tyburec, M.~Handa, J.~Havelka and J.~Zeman.
Minimum-weight frames under subresonant harmonic excitation: Robust
constraints on dynamic compliance, peak input power, and eigenfrequencies.
Preprint (2026). \href{https://arxiv.org/abs/2603.00012}{arXiv:2603.00012}.

\bibitem{niu2018}
B.~Niu, X.~He, Y.~Shan and R.~Yang.
On objective functions of minimizing the vibration response of continuum
structures subjected to external harmonic excitation.
\emph{Structural and Multidisciplinary Optimization}
\textbf{57} (2018), 2291--2307.
\href{https://doi.org/10.1007/s00158-017-1859-1}{doi:10.1007/s00158-017-1859-1}.

\bibitem{jog2002}
C.~S. Jog. Topology design of structures subjected to periodic loading.
\emph{Journal of Sound and Vibration} \textbf{253}(3) (2002), 687--709.
\href{https://doi.org/10.1006/jsvi.2001.4075}{doi:10.1006/jsvi.2001.4075}.

\bibitem{heidari2009}
M.~A. Heidari, R.~Cogill, P.~Sheth and P.~Allaire.
Optimization of peak power in vibrating structures via semidefinite
programming. \emph{50th AIAA/ASME/ASCE/AHS/ASC Structures, Structural
Dynamics, and Materials Conference}, AIAA 2009-2181 (2009).
\href{https://doi.org/10.2514/6.2009-2181}{doi:10.2514/6.2009-2181}.

\bibitem{olhoff2016}
N.~Olhoff and J.~Du.
Generalized incremental frequency method for topological design of continuum
structures for minimum dynamic compliance subject to forced vibration at a
prescribed low or high value of the excitation frequency.
\emph{Structural and Multidisciplinary Optimization}
\textbf{54} (2016), 1113--1141.
\href{https://doi.org/10.1007/s00158-016-1574-3}{doi:10.1007/s00158-016-1574-3}.

\bibitem{ma2025}
S.~Ma, J.~Mare\v{c}ek, V.~Kungurtsev and M.~Tyburec.
Truss topology design under harmonic loads: Peak power minimization
with semidefinite programming.
\emph{Structural and Multidisciplinary Optimization} \textbf{68}, 40 (2025).
\href{https://doi.org/10.1007/s00158-025-03973-5}{doi:10.1007/s00158-025-03973-5}.
\href{https://arxiv.org/abs/2401.16175v2}{arXiv:2401.16175v2}.

\bibitem{jin2020}
C.~Jin, P.~Netrapalli and M.~I. Jordan.
What is local optimality in nonconvex-nonconcave minimax optimization?
In \emph{Proceedings of the 37th International Conference on Machine
Learning}, PMLR \textbf{119} (2020), 4880--4889.
\href{https://proceedings.mlr.press/v119/jin20e.html}{Proceedings and supplementary material}.

\bibitem{still2001}
G.~Still. Discretization in semi-infinite programming: the rate of
convergence. \emph{Mathematical Programming} \textbf{91} (2001), 53--69.
\href{https://doi.org/10.1007/s101070100239}{doi:10.1007/s101070100239}.

\bibitem{zhang2010}
L.~Zhang, S.-Y. Wu and M.~A. L\'opez. A new exchange method for convex
semi-infinite programming. \emph{SIAM Journal on Optimization}
\textbf{20}(6) (2010), 2959--2977.
\href{https://doi.org/10.1137/090767133}{doi:10.1137/090767133}.

\bibitem{oustry2025}
A.~Oustry and M.~Cerulli. Convex semi-infinite programming algorithms with
inexact separation oracles. \emph{Optimization Letters} \textbf{19}
(2025), 437--462.
\href{https://doi.org/10.1007/s11590-024-02148-3}{doi:10.1007/s11590-024-02148-3}.

\bibitem{laurent2009}
M.~Laurent. Sums of squares, moment matrices and optimization over
polynomials. In M.~Putinar and S.~Sullivant (eds.),
\emph{Emerging Applications of Algebraic Geometry}, IMA Volumes in
Mathematics and its Applications \textbf{149}, Springer (2009), 157--270.
\href{https://doi.org/10.1007/978-0-387-09686-5_7}{doi:10.1007/978-0-387-09686-5\_7}.

\bibitem{lasserre2010}
J.~B. Lasserre. A \emph{joint+marginal} approach to parametric polynomial
optimization. \emph{SIAM Journal on Optimization}
\textbf{20}(4) (2010), 1995--2022.
\href{https://doi.org/10.1137/090759240}{doi:10.1137/090759240}.

\bibitem{putinar1993}
M.~Putinar. Positive polynomials on compact semi-algebraic sets.
\emph{Indiana University Mathematics Journal} \textbf{42}(3)
(1993), 969--984.
\href{https://doi.org/10.1512/iumj.1993.42.42045}{doi:10.1512/iumj.1993.42.42045}.
\end{thebibliography}
\end{document}